\documentclass[11pt,letterpaper]{article}
\usepackage[T1]{fontenc}
\usepackage[margin=1.04in]{geometry}
\usepackage{lmodern,amsmath,amssymb,amsthm,mathtools,microtype}
\usepackage{tikz}
\usepackage[hidelinks]{hyperref}
\hypersetup{pdftitle={Boundary measurements and unique continuation for scalar Hölder conductivities},pdfauthor={Mingchang Liu}}
\newtheorem{theorem}{Theorem}[section]
\newtheorem{lemma}[theorem]{Lemma}
\newtheorem{proposition}[theorem]{Proposition}
\newtheorem{corollary}[theorem]{Corollary}
\theoremstyle{definition}
\theoremstyle{remark}
\numberwithin{equation}{section}
\newcommand{\R}{\mathbb R}
\DeclareMathOperator{\divg}{div}
\allowdisplaybreaks[2]
\title{Boundary measurements and unique continuation\\
for scalar Hölder conductivities}
\author{Mingchang Liu}
\date{}
\begin{document}
\maketitle
\begin{abstract}
For the three-dimensional Calder\'on problem on a bounded Lipschitz
domain, the full Dirichlet-to-Neumann map determines every uniformly
positive scalar conductivity in $C^{0,\alpha}$ for $\alpha_*<\alpha\le1$,
where $\alpha_*=(37-2\sqrt{134})/17\approx0.8146$.
Averaging over the directions and radii of characteristic circles makes
the difference of two log conductivities regular enough for an energy estimate.
We also prove strong unique continuation for the conductivity equation
with positive, locally half-H\"older scalar coefficients in every
dimension $n\ge2$.
\end{abstract}

\section{Introduction}\label{sec:intro}
Calderón asked whether boundary voltages and currents determine
the conductivity of a body~\cite{Calderon}. Let \(\Omega\) be a bounded
Lipschitz domain and \(\gamma\) a real scalar conductivity bounded above
and below by positive constants. A boundary voltage \(f\in H^{1/2}(\partial\Omega)\)
gives the weak solution \(u_\gamma^f\in H^1(\Omega)\) of
\(\divg(\gamma\nabla u)=0\) with trace \(f\). Its boundary current
\(\Lambda_\gamma f\in H^{-1/2}(\partial\Omega)\) is given by
\begin{equation}\label{eq:dn}
 \langle\Lambda_\gamma f,\varphi\rangle
   =\int_\Omega\gamma\nabla u_\gamma^f\cdot\nabla v,
 \qquad v\in H^1(\Omega),\quad v|_{\partial\Omega}=\varphi .
\end{equation}
The weak equation makes the integral independent of the lift.
Taking \(v=u_\gamma^\varphi\) gives symmetry. We use the complex
bilinear extension of this map when testing with complex waves.

\begin{theorem}[Three-dimensional inverse uniqueness]\label{thm:inverse}
Let \(\Omega\subset\R^3\) be a bounded Lipschitz domain. Suppose that
\(\gamma_1,\gamma_2\in C^{0,\alpha}(\overline\Omega)\) are uniformly
positive scalar conductivities and that
\[
   \alpha_*<\alpha\le1,\qquad
   \alpha_*=\frac{37-2\sqrt{134}}{17}=0.8146074232\ldots .
\]
If \(\Lambda_{\gamma_1}=\Lambda_{\gamma_2}\), then
\(\gamma_1=\gamma_2\) on \(\overline\Omega\).
\end{theorem}

The classical higher-dimensional proof uses exponentially growing
solutions~\cite{SU}. Brown lowered the regularity required for this
method~\cite{Brown96}, and Uhlmann asked whether Lipschitz continuity
suffices~\cite[Open Problem~1]{Uhlmann}. Haberman and Tataru proved uniqueness
for \(C^1\) conductivities and for Lipschitz conductivities with small
logarithmic gradient~\cite{HT}. Caro and Rogers removed the smallness
condition~\cite{CR}. Caro, García-Ferrero and Rogers record the conjecture
that Lipschitz regularity is sharp on the Hölder scale~\cite[p.~2034]{CGR}.
Already \(\alpha=9/10\) in
Theorem~\ref{thm:inverse} rules out this conjecture in three dimensions.

Sobolev results allow an unbounded gradient. Haberman proved uniqueness
for bounded \(W^{1,n}\) conductivities in dimensions three and
four~\cite{Haberman}. Ham, Kwon and Lee used bilinear estimates to
improve the Sobolev results in dimensions five and six~\cite{HKL}. Ponce-Vanegas sharpened their bounds~\cite{PV}.
Chen, Jiang, Liu and Tao proved uniqueness for bounded \(W^{1,n}\)
conductivities for \(n\ge4\) by averaging trace norms~\cite{CJLT}. Theorem~\ref{thm:inverse}
also applies to conductivities without an integrable gradient. On a periodic
cube, for instance, add a large constant to
\(\sum_{j\ge1}2^{-j\alpha}\cos(2^j x_1)\), \(\alpha_*<\alpha<1\).
Splitting at \(2^j|x-y|\simeq1\) gives the Hölder bound, whereas the
Fourier coefficients of its derivative at \(2^je_1\) grow like \(2^{j(1-\alpha)}\).
For bounded measurable scalar conductivities, a recent preprint gives
nonuniqueness in three dimensions~\cite[Theorem~1.1]{OpenAI}.
In two dimensions uniqueness holds~\cite{AP}.

Our second result concerns solutions for one fixed conductivity.
We say that \(u\) vanishes to infinite order at \(x_0\) if
\(\int_{B_r(x_0)}|u|^2=O_m(r^m)\) as \(r\downarrow0\) for every \(m>0\).
\begin{theorem}[Half-Hölder unique continuation]\label{thm:ucp}
Let \(\Omega\subset\R^n\) be connected and open, \(n\ge2\), and let
\(\gamma\) be a positive real scalar in \(C^{0,1/2}_{\rm loc}(\Omega)\),
locally bounded away from zero. If a weak solution
\(u\in H^1_{\rm loc}(\Omega)\) of \(\divg(\gamma\nabla u)=0\) vanishes
to infinite order at one point, then \(u=0\) in \(\Omega\).
The same conclusion holds if \(u\) vanishes on a nonempty open subset.
\end{theorem}

The endpoint here is the ordinary half-Hölder space. Stronger planar
results are known~\cite{Alessandrini2D}. For Lipschitz principal matrices,
Garofalo and Lin proved strong continuation by frequency estimates~\cite{GL}.
Koch and Tataru treated divergence-form forcing by Carleman estimates~\cite{KT}.
The counterexamples of Miller and Mandache use rough matrix-valued
coefficients~\cite{Miller,Mandache}. Jeznach's first version announced the
scalar case for \(2/3<\alpha<1\). The revision notice records an error
in that proof, and the revised paper leaves the scalar Hölder question
open~\cite[revision notice and \S1.1]{Jeznach}.

\paragraph{The two proofs.}
For continuation (Section~\ref{sec:ucp}), we mollify \(\gamma\) at scale
\(|x-x_0|/\tau\), where \(\tau\) is the Carleman parameter. Dividing
by the smoothed coefficient produces a divergence error of order
\((|x-x_0|/\tau)^{1/2}\) and a first-order coefficient of order
\((\tau/|x-x_0|)^{1/2}\). A negative Sobolev norm controls both errors,
and shrinking the ball makes them small even at the endpoint.

For inverse uniqueness, put \(g=(\log\gamma_1-\log\gamma_2)/2\) and
\(w=(\log\gamma_1+\log\gamma_2)/2\). The limiting equation is
\(\Delta g+\nabla w\cdot\nabla g=0\), but Hölder continuity alone does
not define the product of these gradients. To gain regularity for \(g\),
we use the finite-codimension method of Chen, Jiang, Liu and
Tao~\cite[\S3.2, Proposition~3.5]{CJLT}. In dimension three the
conjugated Laplacian vanishes on a frequency circle, and two translated
copies can be tangent. Averaging over the plane directions
alone leaves an inverse square-root singularity~\cite[Remark~4.4]{CJLT}.
Varying the radius as well controls the time spent near tangency
(Figure~\ref{fig:tangent}). Proposition~\ref{prop:retained-trace} bounds
the error after retaining the linear and quadratic terms.
Lemma~\ref{lem:circle-residue} computes the angular average of the
quadratic term, and Lemma~\ref{lem:quadratic-annulus} bounds it at
each output frequency scale. These estimates improve the regularity
of \(g\) until its limiting equation yields
\(\int e^w|\nabla g|^2=0\).
At \(\alpha=9/10\), a single step gives \(g\in H^{5/4}\)
(Section~\ref{subsec:nine-tenths}). For \(\alpha\) closer to \(\alpha_*\)
the scale must change from one step to the next.

Section~\ref{sec:boundary} gives two consequences. On a ball in three
dimensions, voltages on one open boundary patch and currents on another
determine a conductivity as in Theorem~\ref{thm:inverse} among those
agreeing with it in a collar. On any bounded connected Lipschitz domain,
two ordered, uniformly elliptic conductivities that differ on a set of
positive measure give different powers for every nonconstant real voltage
if one conductivity is locally half-Hölder.

\section{Unique continuation at the half-H\"older endpoint}
\label{sec:ucp}

We prove Theorem~\ref{thm:ucp} by dividing the scalar coefficient by a
smooth approximation.  The resulting divergence and drift errors are
absorbed by a negative-norm Carleman estimate in logarithmic polar
coordinates.  At exponent $1/2$, a fixed spatial rescaling supplies
the smallness.  Throughout, $n\geq2$, solutions may be complex valued,
and cylindrical $L^2$ norms use $dt\,d\omega$.  Constants depend only
on the dimension and fixed smooth cutoffs unless otherwise indicated.

\subsection{Scalar division and the cylindrical equation}

We first work in $B_2=B(0,2)$, with
\[
 \gamma\in C^{0,1/2}(\overline{B_2}),\qquad
 0<m\leq\gamma\leq M,
 \qquad H=[\gamma]_{C^{0,1/2}(B_2)}.
\]
The dimensionless quantity that will be made small is
\begin{equation}
 \mathfrak{k}(\gamma)=\frac{H}{m}\left(1+\frac{M}{m}\right).
 \label{eq:ucp-smallness}
\end{equation}
Fix a nonnegative $\rho\in C_c^\infty(B_1)$ with integral one.  For
$\tau\geq8$ and $0<|x|<3/2$, define
\begin{equation}
 \epsilon(x)=\frac{|x|}{\tau},\qquad
 K_\tau(x,y)=\epsilon(x)^{-n}
       \rho\!\left(\frac{x-y}{\epsilon(x)}\right),\qquad
 \kappa(x)=\int_{B_2}K_\tau(x,y)\gamma(y)\,dy.
 \label{eq:ucp-mollification}
\end{equation}
The kernel is supported inside $B_2$, and $\kappa$ is smooth away from
the origin.  Positivity of the kernel gives $m\leq\kappa\leq M$.
Moreover,
\begin{equation}
 |\gamma(x)-\kappa(x)|\leq H|x|^{1/2}\tau^{-1/2},\qquad
 |\nabla\kappa(x)|\leq C_\rho H|x|^{-1/2}\tau^{1/2}.
 \label{eq:ucp-mollification-bounds}
\end{equation}
For the derivative estimate, differentiate the kernel rather than
$\gamma$.  Its integral is one, so
\[
 \nabla\kappa(x)=\int_{B_2}
       (\gamma(y)-\gamma(x))\nabla_xK_\tau(x,y)\,dy.
\]
Since $|\nabla\epsilon|=\tau^{-1}\leq1/8$, direct differentiation
gives $\int|\nabla_xK_\tau(x,y)|\,dy\leq C_\rho/\epsilon(x)$.
The H\"older bound on the support of the kernel proves
\eqref{eq:ucp-mollification-bounds}.

Let $u\in H^1(B_2)$ solve $\operatorname{div}(\gamma\nabla u)=0$.
Testing this equation against $\psi/\kappa$, for
$\psi\in C_c^\infty(B_{3/2}\setminus\{0\})$, gives
\[
 0=\int\frac{\gamma}{\kappa}\nabla u\cdot\nabla\psi
       -\int\frac{\gamma}{\kappa^2}
                   (\nabla\kappa\cdot\nabla u)\psi.
\]
Thus, in distributions on the punctured ball,
\begin{equation}
 \Delta u=-\operatorname{div}(\beta\nabla u)-b\cdot\nabla u,
 \qquad
 \beta=\frac{\gamma-\kappa}{\kappa},\qquad
 b=\frac{\gamma\nabla\kappa}{\kappa^2}.
 \label{eq:ucp-division}
\end{equation}

Set
\[
 a=\frac{n-2}{2},\qquad x=e^t\omega,\qquad
 U(t,\omega)=u(e^t\omega),\qquad V=e^{at}U,
\]
and write $\nabla_c=(\partial_t,\nabla_\omega)$ and
$\operatorname{div}_c$ for the gradient and divergence on
$\mathbb R\times S^{n-1}$.  Let $e_t$ denote its unit vector in the
$t$ direction.  On functions on the sphere define the nonnegative
self-adjoint operator
\[
 A=(-\Delta_\omega+a^2)^{1/2},\qquad L=\partial_t^2-A^2.
\]
On spherical harmonics of degree $k$, the eigenvalue of $A$ is
$\mu_k=k+a$.  This includes the eigenvalue zero when $n=2$ and $k=0$.

We use $\beta$ also for its pullback to the cylinder, and put
$B=e^t b(e^t\omega)$, expressing the Euclidean vector in the radial
and tangential orthonormal frame.  The cylindrical form of
\eqref{eq:ucp-division} is
\begin{equation}
 LV=\operatorname{div}_c F[V]+G[V],
 \label{eq:ucp-cylinder-equation}
\end{equation}
where the following are linear expressions in $Z$ and its first derivatives:
\begin{align}
 F[Z]&=-\beta(\nabla_c Z-aZe_t),\notag\\
 G[Z]&=-a\beta(\partial_tZ-aZ)
                 -B\cdot(\nabla_c Z-aZe_t).
 \label{eq:ucp-cylinder-sources}
\end{align}
Indeed, changing variables in the weak formulation gives
$U_{tt}+2aU_t+\Delta_\omega U
=-\operatorname{div}_c(\beta\nabla_cU)-2a\beta U_t-B\cdot\nabla_cU$.
Substitution of $\nabla_cU=e^{-at}(\nabla_cV-aVe_t)$ gives
\eqref{eq:ucp-cylinder-sources} in distributions.

It follows from \eqref{eq:ucp-mollification-bounds} that, for $t\leq0$,
\begin{align}
 |\beta|&\leq\frac{H}{m}\tau^{-1/2}e^{t/2},
 & |B|&\leq C_\rho\frac{MH}{m^2}\tau^{1/2}e^{t/2},\notag\\
 |F[Z]|&\leq K\tau^{-1/2}e^{t/2}(|\nabla_c Z|+|Z|),
 & |G[Z]|&\leq K\tau^{1/2}e^{t/2}(|\nabla_c Z|+|Z|),
 \label{eq:ucp-source-bounds}
\end{align}
where $K=C(n,\rho)\mathfrak{k}(\gamma)$.  We fix this dimensional
constant large enough for all the displayed bounds below.

\subsection{A negative-norm Carleman estimate}

For $t\leq0$ define
\begin{equation}
 \varphi(t)=-\tau t+\frac{\tau}{4}e^t,
 \qquad -\tau\leq\varphi'\leq-\frac{3\tau}{4},
 \qquad\varphi''=\frac{\tau}{4}e^t.
 \label{eq:ucp-weight}
\end{equation}
Extend $\varphi'$ constantly to $t>0$, and extend $\varphi$
continuously by integration.  This gives a $C^{1,1}$ function with
bounded first and second derivatives for each fixed $\tau$.
On the full cylinder set
\[
 P_\varphi=(\partial_t-\varphi')^2-A^2,
 \qquad \Lambda=(\tau^2-\partial_t^2+A^2)^{1/2},
 \qquad C_-=-\varphi'-A.
\]
Here $\Lambda$ is defined by the Fourier transform in $t$ and the
spherical-harmonic expansion.  The expression $P_\varphi$ is a bounded
map $H^1\to H^{-1}$ for fixed $\tau$.  On a compactly supported
function it is the usual conjugate $e^\varphi Le^{-\varphi}$.

\begin{lemma}[Half-cylinder estimate]
\label{lem:ucp-carleman}
For $\tau\geq8$ and every $g\in H^1(\mathbb R\times S^{n-1})$
supported in $\{t\leq0\}$,
\begin{equation}
 Y(g):=\|g_t\|_2+\|C_-g\|_2+\|\sqrt{\varphi''}\,g\|_2
 \leq2\sqrt3\,\|\Lambda^{-1}P_\varphi g\|_2.
 \label{eq:ucp-carleman}
\end{equation}
\end{lemma}

\begin{proof}
Begin with one spherical harmonic, whose $A$ eigenvalue is $\mu\geq0$.
Put $\lambda=(\tau^2+\mu^2)^{1/2}$ and
\[
 c_\pm=-\varphi'\pm\mu,\qquad Q_\pm=\partial_t+c_\pm,
 \qquad\Lambda_\lambda=(\lambda^2-\partial_t^2)^{1/2}.
\]
The factors commute because $c_+-c_-=2\mu$ is constant, and
$P_\mu=(\partial_t-\varphi')^2-\mu^2=Q_+Q_-$.
For $f\in C_c^\infty((-\infty,0))$, integration by parts yields
\begin{equation}
 \|Q_-f\|_2^2
 =\|f'\|_2^2+\|c_-f\|_2^2
                   +\|\sqrt{\varphi''}\,f\|_2^2.
 \label{eq:ucp-factor-energy}
\end{equation}
The cross term is $\int c_-(|f|^2)'=\int\varphi''|f|^2$,
also for complex $f$ after taking real parts.

We next prove, uniformly in $\mu$,
\begin{equation}
 \|h\|_2\leq2\|\Lambda_\lambda^{-1}Q_+h\|_2
 \quad(h\in L^2(\mathbb R)).
 \label{eq:ucp-elliptic-factor}
\end{equation}
The extended coefficient $c_+$ is Lipschitz and satisfies
\[
 \frac{3\tau}{4}+\mu\leq c_+\leq\tau+\mu,
 \qquad |c_+'|\leq\frac{\tau}{4}.
\]
For $h\in L^2(\mathbb R)$ define
\[
 \psi(t)=\int_t^\infty
    \exp\!\left(-\int_t^s c_+(q)\,dq\right)h(s)\,ds.
\]
The kernel is bounded by
$\exp(-(3\tau/4+\mu)(s-t))\mathbf1_{s\geq t}$, so the
$L^1$ convolution bound gives
$\|\psi\|_2\leq(3\tau/4+\mu)^{-1}\|h\|_2$.
Differentiation in distributions gives $-\psi'+c_+\psi=h$;
therefore $\psi\in H^1$.  Integration by parts, justified first by
cutoffs and then by $H^1$ approximation, gives
\[
 \|h\|_2^2=\|\psi'\|_2^2+\|c_+\psi\|_2^2
                          +\int c_+'|\psi|^2
 \geq\|\psi'\|_2^2+\frac12\|c_+\psi\|_2^2.
\]
Here $\tau/4\leq\tfrac12(3\tau/4)^2$ for $\tau\geq8$.
Since $\lambda\leq\tau+\mu\leq\tfrac43c_+$, we obtain
\[
 \|\Lambda_\lambda\psi\|_2^2
 =\|\psi'\|_2^2+\lambda^2\|\psi\|_2^2
 \leq\frac{32}{9}\|h\|_2^2\leq4\|h\|_2^2.
\]
The dual norm identity and the equation for $\psi$ now give
\[
 \|\Lambda_\lambda^{-1}Q_+h\|_2
 \geq\frac{|\langle Q_+h,\psi\rangle|}
                {\|\Lambda_\lambda\psi\|_2}
 =\frac{\|h\|_2^2}{\|\Lambda_\lambda\psi\|_2}
 \geq\frac12\|h\|_2.
\]
For $h=0$ the conclusion is immediate.  The pairing above is between
$H^{-1}$ and $H^1$.

Apply \eqref{eq:ucp-elliptic-factor} to $h=Q_-f$, square it,
and use \eqref{eq:ucp-factor-energy}.  For a finite spherical-harmonic
sum, summing these squared inequalities gives
\[
 \|g_t\|_2^2+\|C_-g\|_2^2
             +\|\sqrt{\varphi''}\,g\|_2^2
 \leq4\|\Lambda^{-1}P_\varphi g\|_2^2.
\]
The three-term Cauchy--Schwarz inequality gives \eqref{eq:ucp-carleman}.
To pass to any $H^1$ function supported in $t\leq0$, translate it
left, truncate its left tail with uniformly Lipschitz cutoffs,
truncate the spherical expansion, and smooth in $t$ without crossing
zero.  These approximations converge in $H^1$.  For fixed $\tau$,
both sides of \eqref{eq:ucp-carleman} are $H^1$-continuous, since
$C_-:H^1\to L^2$ and $\Lambda^{-1}P_\varphi:H^1\to L^2$
are bounded.  The inverse $\Lambda^{-1}$ acts on the full cylinder;
no support property of its output is used.
\end{proof}

\subsection{Absorption and the cutoff sources}

The elementary bounds
\begin{equation}
 \|\Lambda^{-1}q\|_2\leq\tau^{-1}\|q\|_2,
 \qquad
 \|\Lambda^{-1}\operatorname{div}_c H_0\|_2\leq\|H_0\|_2
 \label{eq:ucp-negative-source}
\end{equation}
hold for scalar $q$ and cylindrical vector fields $H_0$ in $L^2$.
For the second inequality use duality and
$\|\nabla_c\Lambda^{-1}f\|_2\leq\|f\|_2$, which follows
from the spectral definition of $\Lambda$.  Thus, for sources
supported in $t\leq0$ with the indicated weighted norms finite,
\begin{equation}
 \|\Lambda^{-1}e^\varphi(\operatorname{div}_c F_0+G_0)\|_2
 \leq2\|e^\varphi F_0\|_2+\tau^{-1}\|e^\varphi G_0\|_2.
 \label{eq:ucp-weighted-source}
\end{equation}
Here the weighted distribution on the left means
\[
 \operatorname{div}_c(e^\varphi F_0)
       -\varphi'e^\varphi(F_0)_t+e^\varphi G_0.
\]
The subscript $t$ on a vector denotes its radial component.
The second term costs at most $\|e^\varphi F_0\|_2$, by
$|\varphi'|\leq\tau$ and \eqref{eq:ucp-negative-source}.

The two sources have the same effective size: the scalar source
gains $\tau^{-1}$ in \eqref{eq:ucp-weighted-source}.
To control their derivatives, use $Ag=-\varphi'g-C_-g$ and
the commutation of $A$ with functions of $t$:
\begin{align*}
 \|e^{t/2}\nabla_\omega g\|_2
 &\leq\|e^{t/2}Ag\|_2\\
 &\leq\|C_-g\|_2+\tau\|e^{t/2}g\|_2
 \qquad(\operatorname{supp}g\subset\{t\leq0\}).
\end{align*}
Since $e^{t/2}\leq1$ and $\sqrt{\varphi''}=(\sqrt\tau/2)e^{t/2}$,
\begin{equation}
 \tau^{-1/2}\big\|e^{t/2}(|\nabla_c g|+2\tau|g|)\big\|_2
 \leq\tau^{-1/2}(\|g_t\|_2+\|C_-g\|_2)
            +6\|\sqrt{\varphi''}\,g\|_2
 \leq6Y(g).
 \label{eq:ucp-angular-control}
\end{equation}

Fix a smooth decreasing cutoff $\eta$ with $0\leq\eta\leq1$,
$\eta=1$ on $(-\infty,-1]$, and $\eta=0$ on $[0,\infty)$.

\begin{proposition}[Cutoff estimate at a fixed scale]
\label{prop:ucp-cutoff}
There are constants $\mathfrak{k}_*>0$ and $C$ such that, if
$\mathfrak{k}(\gamma)\leq\mathfrak{k}_*$ and $\tau\geq8$,
then every solution above with $e^\varphi\eta V\in H^1$ satisfies
\begin{equation}
 \|\sqrt{\varphi''}\,e^\varphi\eta V\|_2
 \leq C e^{\varphi(-1)}\|V\|_{H^1([-1,0]\times S^{n-1})}.
 \label{eq:ucp-cutoff}
\end{equation}
\end{proposition}

\begin{proof}
Put $W=\eta V$.  The product rule in distributions is
\begin{equation}
 LW=\operatorname{div}_c F[W]+G[W]
                   +\operatorname{div}_c F_{\mathrm{cut}}+G_{\mathrm{cut}},
 \label{eq:ucp-cutoff-equation}
\end{equation}
where
\begin{align}
 F_{\mathrm{cut}}&=\beta\eta'Ve_t,\notag\\
 G_{\mathrm{cut}}&=(2+\beta)\eta'V_t
                         +(\eta''+B_t\eta')V.
 \label{eq:ucp-exact-cutoff}
\end{align}
Here $B_t$ denotes the radial component.  Indeed,
$F[W]=\eta F[V]-\beta\eta'Ve_t$ and
$G[W]=\eta G[V]-(a\beta+B_t)\eta'V$; combining these identities
with $[L,\eta]V=2\eta'V_t+\eta''V$ cancels the
$a\beta\eta'V$ terms.  No derivative of $\beta$ is taken
outside a divergence.

For $g=e^\varphi W\in H^1$ we have
\[
 e^\varphi(|\nabla_c W|+|W|)
 \leq |\nabla_cg|+2\tau|g|.
\]
It follows from \eqref{eq:ucp-source-bounds},
\eqref{eq:ucp-weighted-source}, and \eqref{eq:ucp-angular-control}
that the interior sources satisfy
\begin{align}
 2\|e^\varphi F[W]\|_2+\tau^{-1}\|e^\varphi G[W]\|_2
 &\leq3K\tau^{-1/2}
      \|e^{t/2}(|\nabla_cg|+2\tau|g|)\|_2\notag\\
 &\leq18K Y(g).
 \label{eq:ucp-absorption}
\end{align}
On $E=[-1,0]\times S^{n-1}$, \eqref{eq:ucp-source-bounds} and
\eqref{eq:ucp-exact-cutoff} give
\begin{align*}
 |F_{\mathrm{cut}}|&\leq CK\tau^{-1/2}e^{t/2}|V|,\\
 |G_{\mathrm{cut}}|&\leq C(1+K)(|V_t|+|V|)
                           +CK\tau^{1/2}e^{t/2}|V|.
\end{align*}
Retaining the factor $\tau^{-1}$ on $G_{\mathrm{cut}}$ gives
\begin{equation}
 2\|e^\varphi F_{\mathrm{cut}}\|_2
       +\tau^{-1}\|e^\varphi G_{\mathrm{cut}}\|_2
 \leq C(1+K)
       \|e^\varphi(|V|+|\nabla_cV|)\|_{L^2(E)}.
 \label{eq:ucp-cutoff-source-bound}
\end{equation}
All weighted sources are therefore in $L^2$, so the locally valid
weighted identity \eqref{eq:ucp-cutoff-equation} holds globally in
$H^{-1}$.  Apply Lemma~\ref{lem:ucp-carleman} and choose
$\mathfrak{k}_*$ so that $36\sqrt3 K\leq1/2$.
Absorbing \eqref{eq:ucp-absorption} yields
\[
 Y(g)\leq C\|e^\varphi(|V|+|\nabla_cV|)\|_{L^2(E)}.
\]
Since $\varphi$ is decreasing, its maximum on $E$ is
$\varphi(-1)$, proving \eqref{eq:ucp-cutoff}.
\end{proof}

The smallness threshold in this proposition is independent of
$\tau$.  To arrange it near a point $y$, let
$\gamma_R(z)=\gamma(y+Rz)$ and $u_R(z)=u(y+Rz)$.
The equation is preserved by this change of variables.  If
$m\leq\gamma\leq M$ and $[\gamma]_{C^{0,1/2}}\leq H$ on
a fixed neighborhood containing $B(y,2R)$, then
\begin{equation}
 \mathfrak{k}(\gamma_R)
 \leq R^{1/2}\frac{H}{m}\left(1+\frac{M}{m}\right).
 \label{eq:ucp-scaling}
\end{equation}
Choose $R$ using this inequality and then keep it fixed while
$\tau\to\infty$.  In particular, a finite ordinary H\"older
seminorm suffices.

\subsection{Local vanishing and propagation}

Assume first that $u$ vanishes to infinite order at the origin:
for every $N>0$ there are $C_N,r_N>0$ such that
\begin{equation}
 \int_{B_r}|u|^2\,dx\leq C_N r^N\qquad(0<r<r_N).
 \label{eq:ucp-infinite-order}
\end{equation}
After a fixed rescaling we may assume the setting and smallness
of Proposition~\ref{prop:ucp-cutoff}.  We verify explicitly that
$g=e^\varphi\eta V\in H^1$ for every fixed $\tau\geq8$.

For a weak solution, testing with $\zeta^2\overline u$ and
taking the real part gives the Caccioppoli inequality
\begin{equation}
 \int\zeta^2|\nabla u|^2
 \leq C(M/m)^2\int|\nabla\zeta|^2|u|^2,
 \label{eq:ucp-caccioppoli}
\end{equation}
for real compactly supported Lipschitz $\zeta$.  Indeed the
cross term is bounded by
$2M\int\zeta|\nabla u||u||\nabla\zeta|$, and Young's
inequality absorbs half of $m\int\zeta^2|\nabla u|^2$.
The test is legitimate by $H^1_0$ approximation.

On an annulus $A_r=\{r/2<|x|<r\}$, choose $\zeta=1$
there, supported in $\{r/4<|x|<2r\}$, with
$|\nabla\zeta|\leq C/r$.  Consequently, for sufficiently
small $r$,
\[
 \int_{A_r}|\nabla u|^2
 \leq C r^{-2}\int_{B_{2r}}|u|^2
 \leq C_N' r^{N-2}.
\]
The polar change of variables gives the exact norm identity
\[
 \int |V|^2\,dt\,d\omega
       =\int |x|^{-2}|u(x)|^2\,dx
\]
on corresponding annuli.  Also
$\nabla_c V=e^{at}(e^t\nabla_xu+aue_t)$ in orthonormal
frames.  Since $e^{\varphi(t)}\leq e^{\tau/4}|x|^{-\tau}$
for $t\leq0$ and $|\varphi'|\leq\tau$, these identities show
that the squared $H^1$ norm of $e^\varphi\eta V$ near $t=-\infty$
is bounded, for fixed $\tau$, by a constant times
\begin{equation}
 \int_{B_{1/2}}\left(
 |x|^{-2\tau}|\nabla u|^2+
 |x|^{-2\tau-2}|u|^2\right)\,dx.
 \label{eq:ucp-weighted-membership}
\end{equation}
Sum over the dyadic annuli $A_{2^{-j}}$.  The $j$th contribution
is at most $C_{N,\tau}2^{-j(N-2\tau-2)}$.  Choose
$N>2\tau+2$ in \eqref{eq:ucp-infinite-order}; the series
converges.  The finitely many remaining annuli cause no problem
because $u\in H^1$ there.  This proves the required membership.
Its bound may depend on $\tau$; only membership, not a uniform
bound, is used at this step.

Write $M_{\mathrm{out}}=\|V\|_{H^1([-1,0]\times S^{n-1})}$.
Fix $T\leq-2$.  On $[T-1,T]$ we have $\eta=1$,
$\varphi(t)\geq\varphi(T)$, and
$\varphi''(t)\geq(\tau/4)e^{T-1}$.  Proposition~\ref{prop:ucp-cutoff} therefore gives
\begin{equation}
 \|V\|_{L^2([T-1,T]\times S^{n-1})}
 \leq C\tau^{-1/2}e^{(1-T)/2}
                  e^{\varphi(-1)-\varphi(T)}M_{\mathrm{out}}.
 \label{eq:ucp-limit-strip}
\end{equation}
The exponent has a strict, uniform sign:
\[
 \varphi(-1)-\varphi(T)
 =\tau(1+T)+\frac{\tau}{4}(e^{-1}-e^T)
 \leq-\frac{3\tau}{4}.
\]
Letting $\tau\to\infty$ in \eqref{eq:ucp-limit-strip} shows
that $V$ vanishes on this strip.  Taking $T=-2,-3,-4,\ldots$
covers $t\leq-2$, so $u=0$ almost everywhere on $B_{e^{-2}}$.
We have proved the local implication
\begin{equation}
 \mathfrak{k}(\gamma)\leq\mathfrak{k}_*,\quad
 u\text{ vanishes to infinite order at }0
 \quad\Longrightarrow\quad u=0\text{ on }B_{e^{-2}}.
 \label{eq:ucp-zero-enlargement}
\end{equation}
In particular, vanishing on any ball centered at zero implies vanishing
on $B_{e^{-2}}$: the premise of \eqref{eq:ucp-infinite-order} then
holds with zero mass for all sufficiently small radii.  The conclusion
has a fixed radius, independent of the initial zero ball.  This is a
local consequence of the estimate, before any global continuation.

Return to a connected open set $\Omega$ and a positive
$\gamma\in C^{0,1/2}_{\mathrm{loc}}(\Omega)$.  We only need
positive lower bounds on compact neighborhoods.  Define
\[
 \mathcal Z=\{y\in\Omega:\ u=0\text{ almost everywhere on
                       some ball centered at }y\}.
\]
It is open.  To prove relative closedness, fix
$x_0\in\overline{\mathcal Z}\cap\Omega$ and
$\overline{B(x_0,4d)}\subset\Omega$.  Let $m>0,M,H$ be common
coefficient bounds on this closed ball.  Choose $0<R_*\leq d$ with
\[
 R_*^{1/2}\frac{H}{m}\left(1+\frac{M}{m}\right)
 \leq\mathfrak{k}_*.
\]
For every $y\in B(x_0,d)$, the ball $B(y,2R_*)$ lies in
$B(x_0,4d)$ and \eqref{eq:ucp-scaling} gives the same smallness
bound for $\gamma(y+R_*\,\cdot)$.  If also $y\in\mathcal Z$,
then $u(y+R_*\,\cdot)$ vanishes to infinite order at zero;
\eqref{eq:ucp-zero-enlargement} therefore gives
$u=0$ almost everywhere on $B(y,e^{-2}R_*)$.
Choosing $|y-x_0|<e^{-2}R_*/2$ puts
$B(x_0,e^{-2}R_*/2)$ inside this zero ball.  Hence
$x_0\in\mathcal Z$.  Connectedness implies that $\mathcal Z$
is empty or all of $\Omega$.

If $u$ vanishes on a nonempty open subset, then
$\mathcal Z\ne\varnothing$, giving weak unique continuation.
If $u$ satisfies \eqref{eq:ucp-infinite-order} at an interior
point, \eqref{eq:ucp-zero-enlargement}, after translation and a fixed
rescaling, gives $\mathcal Z\ne\varnothing$ and thus strong unique
continuation.  When $\mathcal Z=\Omega$,
a countable subcover of its zero balls shows that $u=0$ almost
everywhere in $\Omega$.  This completes the proof of
Theorem~\ref{thm:ucp}.

\section{From equal boundary maps to an exact constrained identity}
\label{sec:identity}

We seek a solution of the form \(Hc+Az\) after conjugating the
conductivity equation. Here \(c\) weights the incident plane waves and \(z\)
determines their correction. The equation for \(z\) is \((J+K)z=-Sc\).
It suffices to solve it for a subspace of incident densities \(c\)
of finite codimension. We follow the partial-inverse construction of
Chen, Jiang, Liu and Tao~\cite[Sections~3--4]{CJLT}.

The aim is to read off the part of the boundary measurement linear in
\(g=(\log\gamma_1-\log\gamma_2)/2\). A quadratic term also survives.
Section~\ref{sec:shell} bounds the average normalized trace norm of the
remaining error by \(O((\log T)^C T^{3-4\alpha})\).
Section~\ref{sec:residue} evaluates the angular average of the quadratic
term, and Section~\ref{sec:bootstrap} uses it to gain regularity for
\(g\). This proof is independent of Theorem~\ref{thm:ucp}.

\subsection{A common positive extension}

\begin{lemma}[Common extension]\label{lem:common-extension}
Let $0<\alpha<1$. Two uniformly positive conductivities in
$C^{0,\alpha}(\overline\Omega)$ on a bounded Lipschitz domain, with equal
full Dirichlet-to-Neumann maps, admit common exterior extensions. After a
translation and dilation these extensions, still denoted by $\gamma_j$,
belong to $C^{0,\alpha}(\mathbb R^3)$, are uniformly positive, equal one
outside a compact subset of $B(0,1)$, and have equal full maps on $B(0,2)$.
\end{lemma}

\begin{proof}
Boundary determination due to Brown~\cite{Brown}, in the form for continuous
conductivities on a Lipschitz domain stated by Brown, Garc\'ia and Zhang
\cite[arXiv v3, Appendix, Theorems~5 and~6]{GZ},
gives equality almost everywhere on $\partial\Omega$; continuity
makes the equality pointwise. Write the common value as $f$, with
$c_0\leq f\leq C_0$ and H\"older seminorm $L$. Since $|x-y|^\alpha$ is a
metric, the function
\[
 f_0(x)=\inf_{y\in\partial\Omega}\{f(y)+L|x-y|^\alpha\}
\]
extends $f$, has the same seminorm, and is at least $c_0$. Choose a smooth
$0\leq\vartheta\leq1$, equal to one near $\overline\Omega$ and compactly
supported in a larger ball, and put
$\gamma_0=\vartheta\min(f_0,C_0)+(1-\vartheta)$.
Glue $\gamma_j$ inside $\Omega$ to $\gamma_0$ outside. For an interior point
$x$ and an exterior point $z$, the first exit point of the segment $[x,z]$
lies on $\partial\Omega$. Applying the two H\"older bounds through this
point proves the H\"older bound across the boundary, without a convexity
assumption on $\Omega$.

To check the boundary map on an enclosing ball, take a solution for the first
extension. Replace its restriction to $\Omega$ by the solution for
$\gamma_2$ with the same trace and leave it unchanged outside $\Omega$.
Matching traces gives an $H^1$ function. Equality of the two interior
Dirichlet-to-Neumann forms shows, against every $H^1$ test function, that
the two energy pairings agree. The new function is therefore a solution
for the second extension, with the same outer trace and outer current.
This proves equality of the outer maps. Dilation gives the stated balls.
\end{proof}

Henceforth set
\begin{equation}\label{eq:log-coefficients}
 h_j=\tfrac12\log\gamma_j\in C^{0,\alpha}_c(B(0,1)),\qquad
 g=h_1-h_2,\qquad w=h_1+h_2.
\end{equation}
The argument below is used for $1/2<\alpha<1$. A Lipschitz coefficient
belongs to every lower H\"older class needed in the final theorem.

\subsection{Conventions and a fixed truncation}

Our Fourier transform is
\(\mathcal Ff(\xi)=\widehat f(\xi)=\int e^{-ix\cdot\xi}f(x)\,dx\),
with inverse factor \((2\pi)^{-3}\). Write $(v,z)=\int vz$ for the bilinear pairing and
$\langle v,z\rangle=(v,\overline z)$ for the Hilbert inner product,
linear in its first argument. For operators between these complex Hilbert
spaces, $C^{\mathsf T}=\overline{C^*}$ denotes the bilinear transpose.
In particular an orthogonal projection satisfies
$\Pi^{\mathsf T}=\overline\Pi$, not generally $\Pi^{\mathsf T}=\Pi$.
The Hilbert--Schmidt pairing is
$\langle C,F\rangle_{\mathrm{HS}}=\operatorname{Tr}(CF^*)$.

Fix a real radial $\psi_0\in C_c^\infty$ with $0\leq\psi_0\leq1$,
equal to one on $|\xi|\leq1$ and zero on $|\xi|\geq2$. Set
\[
 P_{\leq R}=\psi_0(D/R),\quad P_{>R}=I-P_{\leq R},\quad
 P_M=\psi_0(D/M)-\psi_0(2D/M)\quad(M\text{ dyadic}).
\]
The support of the low-pass multiplier is $|\xi|\leq2R$;
the high-pass multiplier vanishes on $|\xi|\leq R$.
We use the standard dyadic decomposition and Bernstein estimates
\cite[Ch.~2]{Bahouri}. For $M\geq1$, compact support and the H\"older difference estimate imply
$\|P_Mh_j\|_2+\|P_Mh_j\|_\infty\lesssim M^{-\alpha}$.
Implicit constants may depend on the fixed coefficients, their ellipticity,
$\alpha$, and the cutoffs, but not on the parameters below.

Fix $T\geq100$, let $\tau=tT$ with $1\leq t\leq2$, and set
\begin{equation}\label{eq:fixed-truncation}
 \begin{gathered}
 N=20T,\qquad \ell_j=P_{\leq N}h_j,\quad q_j=P_{>N}h_j,\qquad
 u_j=\widetilde h_j=\chi_1\ell_j,\\
 e_j=(1-\chi_1)\ell_j,\quad r_j=h_j-u_j=q_j+e_j,\qquad
 \eta_j=e^{2r_j}-1,\quad V_j=\Delta u_j.
 \end{gathered}
\end{equation}
Here $\chi_1$ is smooth, supported in $B(0,3/2)$ and equal to one on
$B(0,5/4)$.
The truncation is fixed while $a$ and $t$ vary. In particular,
\[
 \gamma_j=e^{2u_j}(1+\eta_j),\qquad
 \|\nabla u_j\|_\infty\lesssim T^{1-\alpha},\quad
 \|V_j\|_\infty\lesssim T^{2-\alpha},\quad
 \|r_j\|_\infty\lesssim T^{-\alpha}.
\]
The support separation in $e_j$ and the Schwartz kernel of the low pass
give, for every fixed $m,k,A$, the bound
$\|\langle x\rangle^m e_j\|_{H^k}\lesssim_{m,k,A}T^{-A}$.
Although $q_j$ and $e_j$ separately have tails, $r_j,\eta_j,u_j$ are
supported in $B(0,3/2)$.

\subsection{The weak Liouville change and its sources}

For $a\in S^2$ put
\begin{equation}\label{eq:characteristic-symbol}
 \begin{split}
 d_{a,\tau}(\xi)&=|\xi|^2-\tau^2-2i\tau a\cdot\xi,\qquad
 \Sigma_{a,\tau}=\{\xi:|\xi|=\tau,\ a\cdot\xi=0\},\\
 A&=|d_{a,\tau}(D)|^{-1/2},\qquad
 J_\pm=d_{\pm a,\tau}(D)/|d_{a,\tau}(D)|,\\
 R_\pm&=J_\pm^{-1}=J_\mp,\qquad D_\pm=\nabla\pm\tau a.
 \end{split}
\end{equation}
Symbols on the measure-zero circle can be assigned arbitrary values.
The operator $A$ is independent of the sign, is symmetric for both
pairings, and maps $L^2$ to $H^1_{\mathrm{loc}}$. The localized bounds are
\begin{equation}\label{eq:localized-A}
 \|\langle x\rangle^{-2}A\|_{2\to2}\lesssim T^{-1/2},\qquad
 \|\langle x\rangle^{-2}D_\pm A\|_{2\to2}\lesssim T^{1/2}.
\end{equation}
These follow by summing the sharper shell bounds \eqref{eq:shell-local},
proved below by localizing the integrable codimension-two singularity.
The multiplier $A$ is not bounded globally on $L^2$.

On the incident Hilbert space $\mathcal H_a=L^2(S^1(a^\perp),d\sigma)$,
where $d\sigma$ is ordinary, unnormalized unit-circle arclength, define
\begin{equation}\label{eq:Herglotz}
 (Hc)(x)=\tau^{1/2}\int_{S^1(a^\perp)}e^{i\tau b\cdot x}c(b)\,d\sigma(b).
\end{equation}
Thus $H_{-a,\tau}=H_{a,\tau}$. Localization gives
$\|\langle x\rangle^{-2}H\|\lesssim1$ and
$\|\langle x\rangle^{-2}D_\pm H\|\lesssim T$.
The localized Gram-kernel proof is given in Section~\ref{sec:shell}.

Define, with all coefficient integrals over $\mathbb R^3$,
\begin{equation}\label{eq:weak-Phi}
 \Phi_{j,\pm}(v,z)=\int(V_j+|\nabla u_j|^2)vz
  +\int\eta_j(D_\pm v-v\nabla u_j)\cdot(D_\mp z-z\nabla u_j).
\end{equation}
These are continuous local $H^1$ forms and
$\Phi_{j,\pm}(v,z)=\Phi_{j,\mp}(z,v)$. Define the bounded volume and
source operators by
\begin{equation}\label{eq:source-operators}
 (K_{j,\pm}z,y)=\Phi_{j,\pm}(Az,Ay),\qquad
 (S_{j,\pm}c,y)=\Phi_{j,\pm}(Hc,Ay),\qquad
 T_{j,\pm}=J_\pm+K_{j,\pm}.
\end{equation}
In particular $K_{j,\pm}^{\mathsf T}=K_{j,\mp}$.
All source operators are Hilbert--Schmidt at each fixed parameter: the
localized bounds applied to each smooth incident plane wave give a uniformly
bounded $L^2$ source, and the incident circle has finite measure.

\begin{lemma}[Exact weak solutions and cancellation]\label{lem:weak-collapse}
Suppose $T_{1,+}z_1=-S_{1,+}c_1$ and $T_{2,-}z_2=-S_{2,-}c_2$.
Then $v_j=Hc_j+Az_j$ defines exact weak solutions
\[
 U_1=e^{-u_1}e^{\tau a\cdot x}v_1,\qquad
 U_2=e^{-u_2}e^{-\tau a\cdot x}v_2
\]
for $\gamma_1,\gamma_2$ on $B(0,2)$. Equality of the boundary maps implies
\begin{equation}\label{eq:weak-collapse}
 \begin{split}
 0={}&\Phi_{1,+}(Hc_1,Hc_2)-\Phi_{2,-}(Hc_2,Hc_1)\\
 &+(S_{1,-}c_2,z_1)-(S_{2,+}c_1,z_2).
 \end{split}
\end{equation}
\end{lemma}

\begin{proof}
For a compactly supported smooth physical test $\varphi$, set
$\psi=e^{u_1}e^{\tau a\cdot x}\varphi$ and choose $y\in L^2$ with
$\widehat y=|d_{a,\tau}|^{1/2}\widehat\psi$, so $Ay=\psi$.
Integration by parts only on the smooth function $u_1$ gives
\[
 \int\gamma_1\nabla U_1\cdot\nabla\varphi
 =\int D_+v_1\cdot D_-\psi+\Phi_{1,+}(v_1,\psi)
 =(T_{1,+}z_1+S_{1,+}c_1,y)=0.
\]
The incident kinetic term vanishes because
$(\tau a+i\tau b)\cdot(\tau a+i\tau b)=0$, and the kinetic multiplier
on $Az_1$ is $d_{a,\tau}|d_{a,\tau}|^{-1}=J_+$.
The second solution uses the opposite signs. This calculation never
differentiates the rough coefficient $h_j$.

Write $W_1=e^{\tau a\cdot x}v_1$ and $W_2=e^{-\tau a\cdot x}v_2$.
In the first boundary pairing use the extension $e^{-u_1}W_2$ of the
second solution's boundary value; both smooth truncations vanish near the
outer boundary. In the second pairing use $e^{-u_2}W_1$. Subtraction gives
\[
 0=\Phi_{1,+}(v_1,v_2)-\Phi_{2,-}(v_2,v_1),
\]
since both kinetic integrals equal $\int\nabla W_1\cdot\nabla W_2$.
The volume equations further give
$\Phi_{1,+}(v_1,Az_2)=-(J_+z_1,z_2)$ and
$\Phi_{2,-}(v_2,Az_1)=-(J_-z_2,z_1)$.
They cancel because $J_+^{\mathsf T}=J_-$. Expanding the two remaining
arguments gives \eqref{eq:weak-collapse}.
\end{proof}

\subsection{A spectral constraint and the projected identity}

We first modify the correction operator on finitely many volume modes
to make it invertible. We then select incident densities whose corrections
have no component in those modes, so the modified equation agrees with
the original one.

Put $\delta(\xi)=\operatorname{dist}(\xi,\Sigma_{a,\tau})$.
The near-circle projections $P_s$ are the Fourier projections onto
$\{\delta\le1\}$, with label $s=T^{-1}$, and the dyadic distance
annuli in $\{1<\delta\le T/2\}$, labelled by their upper radius $Ts$.
Thus their labels range from $T^{-1}$ to $1/2$.
Section~\ref{sec:shell} gives the full partition, including the coarse
finite label $s=1$ and the far-frequency label $s=\infty$.
From the finite projections select the blocks
\[
 B_j=\sum_{(s,r)\in\mathcal B_T}P_sAV_jAP_r,\qquad
 \mathcal B_T=\{(s,r):sr\leq C_0(1+\log T)^2T^{-2\alpha}\}.
\]
For large $T$ these are near-circle blocks, where the operator norm need
not be small. Choose $C_0$ sufficiently large depending on the fixed
coefficient bounds and $\alpha$, then $T\geq T_0(C_0)$ sufficiently large.
The shell summation in Section~\ref{sec:shell} proves, uniformly in $a,t$,
that $B_j$ is Hilbert--Schmidt and
\begin{equation}\label{eq:spectral-input}
 \|K_{j,\pm}-B_j\|\leq\tfrac1{10},\qquad
 \mathbb E_{a,t}\|B_j\|_{\mathrm{HS}}^2
       \lesssim (1+\log T)^C T^{3-4\alpha}.
\end{equation}
Since $V_j$ is real and the pair selection is symmetric, $B_j=B_j^*$.
The real even multipliers $A,P_s$ also commute with complex conjugation,
so $B_j^{\mathsf T}=B_j$.
The following construction is consequently spectral, with no choice of an
eigenbasis:
\begin{equation}\label{eq:spectral-constraint}
 \begin{gathered}
 Q_j=\mathbf1_{[-1/5,1/5]}(B_j),\qquad
 G_{j,\pm}=K_{j,\pm}-B_j,\qquad
 K'_{j,\pm}=G_{j,\pm}+B_jQ_j,\\
 T'_{j,\pm}=J_\pm+K'_{j,\pm},\qquad
 d_j=\operatorname{rank}(I-Q_j)\leq25\|B_j\|_{\mathrm{HS}}^2.
 \end{gathered}
\end{equation}
Thus \eqref{eq:spectral-input} controls the average discarded dimension.
Since $\|K'_{j,\pm}\|\leq3/10$, a Neumann series gives
$\|(T'_{j,\pm})^{-1}\|\leq10/7$, and
$K_{j,\pm}-K'_{j,\pm}=B_j(I-Q_j)$.
Functional calculus gives $Q_j^{\mathsf T}=Q_j$ and $B_jQ_j=Q_jB_j$;
thus $(K'_{j,+})^{\mathsf T}=K'_{j,-}$ and
$(T'_{j,+})^{\mathsf T}=T'_{j,-}$ with these common choices.

Let $\Pi_1,\Pi_2$ be the orthogonal projections onto
\begin{equation}\label{eq:incident-constraints}
 \mathcal M_1=\ker\big((I-Q_1)(T'_{1,+})^{-1}S_{1,+}\big),\qquad
 \mathcal M_2=\ker\big((I-Q_2)(T'_{2,-})^{-1}S_{2,-}\big).
\end{equation}
The constraint says that the provisional correction has no component in
the discarded volume eigenspace. Each incident space thus loses at most
$d_j$ dimensions. For
$c_j\in\mathcal M_j$, set
$z_1=-(T'_{1,+})^{-1}S_{1,+}c_1$ and
$z_2=-(T'_{2,-})^{-1}S_{2,-}c_2$.
Then $z_j=Q_jz_j$, and hence $T_{1,+}z_1=-S_{1,+}c_1$ and
$T_{2,-}z_2=-S_{2,-}c_2$ exactly. Invertibility of $T_{j,\pm}$ on the
whole volume space has not been used.

For clarity, define the full direct operator $\mathcal D$ by
\[
 (\mathcal Dc_1,c_2)=\Phi_{1,+}(Hc_1,Hc_2)-\Phi_{2,-}(Hc_2,Hc_1).
\]
The exact constrained identity is
\begin{equation}\label{eq:projected}
 \overline\Pi_2\left[
 \mathcal D-S_{1,-}^{\mathsf T}(T'_{1,+})^{-1}S_{1,+}
 +\big(S_{2,+}^{\mathsf T}(T'_{2,-})^{-1}S_{2,-}\big)^{\mathsf T}
 \right]\Pi_1=0.
\end{equation}
This follows from \eqref{eq:weak-collapse}. The transpose around the entire
second source product records the reversal of $c_1,c_2$ for the second
conductivity. The conjugate on the left projection follows from
$\Pi_2^{\mathsf T}=\overline\Pi_2$.

Section~\ref{sec:shell} expands these inverses inside the compression.
It retains the two-linear-source products $X_1,X_2$ and estimates the
remaining terms before removing the constraints. The resulting identity
\eqref{eq:retained-master} removes compression only from
$\mathcal D,X_1,X_2$.

\subsection{Testing and parameter integration}

For a Schwartz test function $f$, let $F_f=H^{\mathsf T}M_fH$.
In the order (output $b_2$, input $b_1$), its kernel is
\begin{equation}\label{eq:test-kernel}
 F_f(b_2,b_1)=\tau\widehat f(-k),\qquad k=\tau(b_1+b_2).
\end{equation}
For any Hilbert--Schmidt kernel $Y$ on the incident space,
\begin{equation}\label{eq:tested-identity}
 \tau^{-1}\langle Y,F_f\rangle_{\mathrm{HS}}
 =\int\!\!\int Y(b_2,b_1)
       \overline{\widehat f(-\tau(b_1+b_2))}\,d\sigma(b_1)d\sigma(b_2).
\end{equation}
The conjugation belongs to the test, not to either conductivity factor.
The direct kernel can also be read without operator notation. Put
$\zeta_1=\tau a+i\tau b_1$ and $\zeta_2=-\tau a+i\tau b_2$.
Then $\zeta_1+\zeta_2=ik$, $\zeta_1\cdot\zeta_2=-|k|^2/2$, and
\begin{equation}\label{eq:direct-kernel}
 \begin{split}
 \mathcal D(b_2,b_1)&=\tau\int e^{ik\cdot x}
 \left[\mathfrak d_1(x,k)-\mathfrak d_2(x,k)\right]dx,\\
 \mathfrak d_j&=V_j+|\nabla u_j|^2
 +\eta_j\left(-\tfrac{|k|^2}{2}-ik\cdot\nabla u_j+|\nabla u_j|^2\right).
 \end{split}
\end{equation}
Section~\ref{sec:residue} combines the quadratic direct terms with
$-X_1+X_2$ before taking the large-parameter limit.

Throughout the inverse proof, $\mathbb E$ and $L^2(\nu)$ use the probability
measure $d\nu=da\,\rho(t)\,dt$, where $da$ is normalized surface measure
on $S^2$ and $\rho\in C_c^\infty((1,2))$ is fixed, nonnegative, and has
integral one. With $t$ fixed, $\mathbb E_a$ averages over $a$ alone.

\begin{lemma}[Measurable constraints]\label{lem:measurable-constraints}
For each fixed $T\geq T_0(C_0)$ the operators $Q_j,\Pi_j$ above are
measurable in the strong operator sense in $(a,t)$, after measurable
identification of the incident circles. All norms and ranks used in the
parameter averages are measurable.
\end{lemma}

The proof in Appendix~\ref{app:measurability} constructs the projections on
fixed separable spaces. The averages below are therefore ordinary integrals.

\section{Averaged shells and the trace remainder}\label{sec:shell}

Keep \(1/2<\alpha<1\), \(N=20T\), \(\tau=tT\), and \(L=1+\log T\).
Average with \(d\nu=\rho(t)\,da\,dt\), where \(da\) is normalized surface
measure and \(0\le\rho\in C_c^\infty((1,2))\) has integral one.
Constants may depend on the support, \(C^\alpha\) bounds and \(\rho\).
We write \(\|\cdot\|_1\) for trace norm and omit the sign and
conductivity indices in uniform estimates.

\begin{proposition}[Trace estimate after removing the incident constraints]
\label{prop:retained-trace}
For \(1/2<\alpha<1\) and sufficiently large \(T\), take \(u_j,q_j\) from \eqref{eq:fixed-truncation} and define the
linear incident source by
\[
 (S_{j,\ell,\pm}c,v)
 =\int_{\mathbb R^3}\big[(\Delta u_j)Hc\,Av
       +2q_jD_\pm Hc\cdot D_\mp Av\big]\,dx.
\]
The remainder $S_{j,\pm}-S_{j,\ell,\pm}$ is given in
\eqref{eq:nonlinear-source}; it includes the rapidly decaying
spatial-cutoff error. Set
\[
 X_1=S_{1,\ell,-}^{\mathsf T}R_+S_{1,\ell,+},
 \qquad
 X_2=\big(S_{2,\ell,+}^{\mathsf T}R_-S_{2,\ell,-}\big)^{\mathsf T}.
\]
If the full boundary maps agree, the direct term \(\mathcal D\)
in \eqref{eq:projected} satisfies
\[
  \mathbb E\!\left[\tau^{-1}\|\mathcal D-X_1+X_2\|_1\right]
        \lesssim L^C T^{3-4\alpha}.
\]
\end{proposition}

The volume-shell estimate controls the dimension of the discarded space;
the incident-shell estimate controls the signal lost there. Together they
prove the proposition.

\subsection{Shells and local bounds}
Write \(A_s\) for a frequency shell and \(P_s=\mathbf 1_{A_s}(D)\)
for its projection. Let \(\delta\) be the distance to the characteristic
circle \(\Sigma=\{\xi:a\cdot\xi=0,\ |\xi|=\tau\}\).
Give \(\{\delta\le1\}\) the label \(s=T^{-1}\). Partition
\(1<\delta\le T/2\) into dyadic annuli of outer radius \(Ts\), starting
at radius one with \(1<Ts\le2\). The rest of \(\{|\xi|\le4T\}\) has
label \(s=1\), and \(\{|\xi|>4T\}\) has label \(s=\infty\).
Put \(\lambda_s=s\) for finite labels and \(\lambda_\infty=1\).
Unrestricted sums include all \(O(L)\) labels, independently of \(t\).
The projections are even and mutually orthogonal, sum to the identity,
and commute with \(R_\pm\). In particular
\begin{equation}\label{eq:shell-sums}
 \sum_s\lambda_s^{-1}\lesssim T,\qquad
 \sum_{s\le u}s\lesssim u\quad(T^{-1}\le u\le1).
\end{equation}
The second sum is over finite labels.

\begin{lemma}[Cube summation]\label{lem:cube-summation}
Let $Q_m=m+[-1/2,1/2)^3$, $m\in\mathbb Z^3$, and
$W(z)=\langle z\rangle^{-\beta}$, $\beta>3$. Suppose $w_i\ge0$ is
supported in $E_i$ and $\int_{Q_m}w_i\le\mu_i$ for every $m$.
Let $U_i$ be the union of the cubes meeting $E_i$. Then
\begin{align}\label{eq:cube-sums}
 \int w_1(\xi)W(\xi-z)\,d\xi
 &\lesssim\mu_1\int_{U_1}W(x-z)\,dx,\notag\\
 \iint w_1(\xi)w_2(\eta)W(\xi-\eta-z)\,d\xi d\eta
 &\lesssim\mu_1\mu_2\int W(v-z)
               |U_1\cap(U_2+v)|\,dv.
\end{align}
\end{lemma}
\begin{proof}
Write $\mathcal I_i=\{m:Q_m\cap E_i\ne\varnothing\}$.
A bounded change in the argument changes $W$ by at most a fixed
factor. The first integral is therefore bounded by
$C\mu_1\sum_{m\in\mathcal I_1}W(m-z)$, which is comparable to
$\mu_1\int_{U_1}W(x-z)\,dx$. The double integral is bounded by
\[
 C\mu_1\mu_2\sum_{m\in\mathcal I_1,\,n\in\mathcal I_2}
 W(m-n-z)
 \lesssim\mu_1\mu_2\int_{U_1}\int_{U_2}
                 W(x-y-z)\,dy\,dx.
\]
Substitute $v=x-y$; Tonelli applies to these nonnegative integrands.
If $f$ has fixed compact support, choose $\chi=1$ there.
Cauchy--Schwarz in $\widehat f=(2\pi)^{-3}\widehat\chi*\widehat f$ gives
$|\widehat f|^2\lesssim W*|\widehat f|^2$, for any fixed $\beta$, with a constant depending on $\chi$.
\end{proof}

For $D_\pm=\nabla\pm\tau a$, the localized multiplier estimates are
\begin{equation}\label{eq:shell-local}
 \|\langle x\rangle^{-2}AP_s\|_{2\to2}
       \lesssim T^{-1}\lambda_s^{-1/2},\qquad
 \|\langle x\rangle^{-2}D_\pm AP_s\|_{2\to2}
       \lesssim\lambda_s^{-1/2}.
\end{equation}
Away from the inner tube these follow from the pointwise multipliers:
$|d|\gtrsim T^2s$ on finite ordinary shells and $|d|\gtrsim|\xi|^2$
on the high block. For the inner tube the exact factorization is
\[
 |d(\xi)|^2=
 ((|\xi_\perp|-\tau)^2+(a\cdot\xi)^2)
 ((|\xi_\perp|+\tau)^2+(a\cdot\xi)^2).
\]
Consequently each unit cube has $\int_{\text{cube}\cap\{\delta\le1\}}
|d|^{-1}\lesssim T^{-1}$: the two normal coordinates give
$T^{-1}\int_0^1 r^{-1}r\,dr$. Blurring $|\widehat{\chi f}|^2$ as above and applying
Lemma~\ref{lem:cube-summation} gives
$\|AP_s\chi f\|_2^2\lesssim(T^2s)^{-1}\|f\|_2^2$.
Duality bounds $\chi AP_s$, and $|i\xi\pm\tau a|\lesssim T$
on the inner tube gives the differentiated estimate. Constants are uniform under spatial translation;
squaring and summing with the summable weights $\langle m\rangle^{-4}$
proves \eqref{eq:shell-local}. Fixed enlargements of shells obey the same bounds.

The normalization $Hc=\tau^{1/2}\int c(b)e^{i\tau b\cdot x}\,d\sigma(b)$
has localized $L^2$ norm $O(1)$. Indeed its weighted Gram kernel is
$\tau\widehat\chi(\tau(b-b'))$; its integral in $b'$ is bounded because
the significant arc has length $O(T^{-1})$. Schur's test proves the
claim, and a derivative on $H$ costs $O(T)$.

\subsection{Averaging overlap and incidence}
\begin{figure}[ht]
\centering
\begin{tikzpicture}[x=.95cm,y=.95cm,
    every node/.style={font=\small},
    centerline/.style={black,line width=.55pt},
    bandedge/.style={black!30,line width=.2pt}]
  \foreach \xc/\rad/\paneltitle/\tvalue in
    {2.1/1/{(a) Tangency}/{1.5},7.05/1.266666667/{(b) Transverse}/{1.9}} {
    \begin{scope}[shift={(\xc,0)}]
      \node at (0,2.4) {\paneltitle};
      \draw[<->,line width=.4pt] (-1,1.6)--(1,1.6)
        node[midway,above] {$D=3T$};
      \pgfmathsetmacro{\outerrad}{\rad+.10}
      \pgfmathsetmacro{\innerrad}{\rad-.10}
      \foreach \cx in {-1,1} {
        \fill[black!12,even odd rule]
          (\cx,0) circle (\outerrad) (\cx,0) circle (\innerrad);
      }
      \begin{scope}[even odd rule]
        \clip
          (-1,0) circle (\outerrad) (-1,0) circle (\innerrad);
        \fill[black!55,even odd rule]
          (1,0) circle (\outerrad) (1,0) circle (\innerrad);
      \end{scope}
      \foreach \cx in {-1,1} {
        \draw[bandedge] (\cx,0) circle (\outerrad);
        \draw[bandedge] (\cx,0) circle (\innerrad);
      }
      \draw[centerline] (-1,0) circle (\rad);
      \draw[centerline,dash pattern=on 2.5pt off 1.8pt]
        (1,0) circle (\rad);
      \foreach \cx in {-1,1} {
        \draw[black,fill=white,line width=.5pt] (\cx,0) circle (1.5pt);
      }
      \node at (0,-2.1) {$\tau/T=\tvalue$};
    \end{scope}
  }
  \begin{scope}[shift={(10.65,-1.15)}]
    \node at (1.9,3.55) {(c) Varying the radius};
    \node[anchor=west] at (0,2.75) {Arc fraction $f(t)$};
    \pgfmathdeclarefunction{arcfraction}{1}{%
      \pgfmathparse{(acos(max(-1,min(1,(9-0.08*#1-0.0016)/(6*#1))))
                   -acos(max(-1,min(1,(9+0.08*#1-0.0016)/(6*#1)))))/180}%
    }
    \fill[black!12]
      (0,0)--(1.728,0)
      -- plot[domain=1.48:1.52,samples=81,variable=\t]
        ({3.6*(\t-1)},{30*arcfraction(\t)})
      -- plot[domain=1.52:1.60,samples=101,variable=\t]
        ({3.6*(\t-1)},{30*arcfraction(\t)})
      -- plot[domain=1.60:2,samples=101,variable=\t]
        ({3.6*(\t-1)},{30*arcfraction(\t)})
      --(3.6,0)--cycle;
    \draw[black,line width=.7pt]
      (0,0)--(1.728,0)
      -- plot[domain=1.48:1.52,samples=81,variable=\t]
        ({3.6*(\t-1)},{30*arcfraction(\t)})
      -- plot[domain=1.52:1.60,samples=101,variable=\t]
        ({3.6*(\t-1)},{30*arcfraction(\t)})
      -- plot[domain=1.60:2,samples=101,variable=\t]
        ({3.6*(\t-1)},{30*arcfraction(\t)});
    \draw[black,line width=.4pt,dash pattern=on 2pt off 1.5pt]
      (0,{30*.01123})--(3.6,{30*.01123});
    \node[anchor=south east,font=\scriptsize,inner sep=1.5pt]
      at (1.68,{30*.01123}) {mean $0.011$};
    \node[anchor=west,font=\footnotesize,inner sep=2.5pt]
      at ({3.6*(1.52-1)},{30*arcfraction(1.52)}) {$0.074$};
    \fill ({3.6*(1.5-1)},{30*arcfraction(1.5)}) circle (1.3pt)
      node[left=2pt,font=\footnotesize] {(a)};
    \fill ({3.6*(1.9-1)},{30*arcfraction(1.9)}) circle (1.3pt)
      node[above=2pt,font=\footnotesize] {(b)};
    \draw[->,line width=.4pt] (0,0)--(3.85,0);
    \draw[->,line width=.4pt] (0,0)--(0,2.6);
    \foreach \t/\lab in {1/1,1.5/1.5,2/2} {
      \draw[line width=.4pt] ({3.6*(\t-1)},.055)--({3.6*(\t-1)},-.055)
        node[below=2pt] {$\lab$};
    }
    \foreach \f/\lab in {0/0,.04/{0.04},.08/{0.08}} {
      \draw[line width=.4pt] (.055,{30*\f})--(-.055,{30*\f})
        node[left=2pt] {$\lab$};
    }
    \node at (1.8,-.95) {$\tau/T$};
  \end{scope}
\end{tikzpicture}
\caption{Two circles in \(a^\perp\) with radius \(\tau\) and center
separation \(D=|v_\perp|=3T\). In (a,b) the dark regions are the
overlap of the bands, drawn wider for visibility. In (c) the curve is
the fraction of the solid circle within \(R_2=0.04T\) of the dashed one,
as \(t=\tau/T\) varies. Tangency occurs at \(t=1.5\). The fraction peaks
at \(t=1.52\), while its uniform mean on \([1,2]\) is about \(0.011\).
In \eqref{eq:overlap} the radial weight is smooth and the plane normal also varies.}
\label{fig:tangent}
\end{figure}
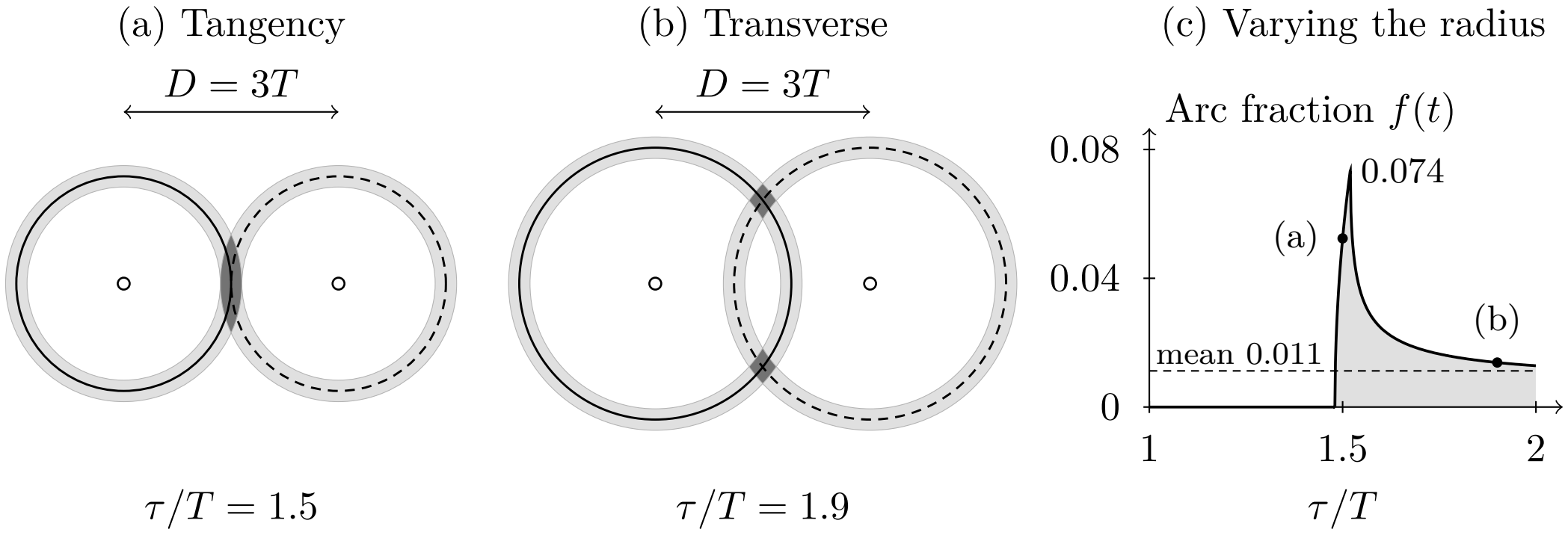

\begin{lemma}\label{lem:tube-volume}
For finite labels $s\le r$, and $V=\Delta\widetilde h$, one has
\begin{equation}\label{eq:volume-hs}
 \mathbb E\|P_sAM_VAP_r\|_{\mathrm{HS}}^2
       \lesssim T^{3-2\alpha}sr.
\end{equation}
For the incident source $S_\Delta=AM_VH$, including the high block,
\begin{equation}\label{eq:incident-hs}
 \mathbb E\|P_sS_\Delta\|_{\mathrm{HS}}^2
       \lesssim T^{3-2\alpha}\lambda_s.
\end{equation}
\end{lemma}
\begin{proof}
Figure~\ref{fig:tangent} shows the tangency that occurs at one radius.
To estimate its average, put $\mathcal T_R=\{\delta\le R\}$,
$R_1\le R_2\le\epsilon_0T$, and $v_\perp=v-(a\cdot v)a$.
Choose a sufficiently large absolute constant $C_1$, then a sufficiently
small absolute $\epsilon_0$ with $C_1\epsilon_0<1/2$.
Write $m=|v|$. For $m\le C_1R_2$, the volume of the smaller tube
gives the bound $CTR_1^2$, without any averaging. For $m>5T$
the intersection is empty: both untranslated tubes lie in the ball of radius
$2T+R_2$, and $2(2T+R_2)<5T$.
It remains to treat $C_1R_2<m\le5T$. The intersection
$\mathcal T_{R_1}\cap(\mathcal T_{R_2}+v)$ is empty unless
$|a\cdot v|\le R_1+R_2$. This slab event has spherical
probability at most $2R_2/m$ and implies
$D:=|v_\perp|\asymp m$, with fixed comparison constants.
Slice in the $a$ direction (length $O(R_1)$), then use polar
coordinates $y=ue^{i\theta}$ in $a^\perp$, with $|u-\tau|\le R_1$.
The other annulus imposes
\[
 |\cos\theta-c|\le\epsilon,\qquad
 c=\frac{u^2+D^2-\tau^2-R_2^2}{2uD},\quad
 \epsilon=\frac{\tau R_2}{uD}.
\]
The angular measure is at most
$C\epsilon(\epsilon+|1-|c||)^{-1/2}$, as follows by integrating
$(1-z^2)^{-1/2}$ over $[c-\epsilon,c+\epsilon]\cap[-1,1]$.
For $C_1R_2/2<D\le T$, we have
$c=D/(2\tau)+O(R_2/D)$ and $\epsilon=O(R_2/D)$.
Our choices of constants keep the allowed cosine away from $\pm1$,
giving measure $O(R_2/D)$. In the remaining range $T\le D\le5T$,
take $\epsilon_0$ small enough that
$c=D/(2\tau)+O(R_2/T)\ge1/8$. Thus $|1-|c||=|1-c|$, and exactly
\[
 1-c=\frac{\tau}{u}\left(1-\frac D{2\tau}\right)
       +\frac{(u-\tau)(2D-u-\tau)+R_2^2}{2uD}.
\]
The last term is $O(R_2/T)$, while $\epsilon\asymp R_2/T$ and
$\tau/u\asymp1$. To justify absorption with fixed constants, set
$h=|1-D/(2\tau)|$ and choose a fixed large $A_0$. If
$h\le A_0R_2/T$, both $\epsilon+|1-c|$ and $R_2/T+h$ are
comparable to $R_2/T$; if $h>A_0R_2/T$, the remainder is at most
half the leading term and both are comparable to $h$. The angular
measure is consequently bounded by
\[
 C\frac{R_2}{T}
 \left(\frac{R_2}{T}+\left|1-\frac D{2tT}\right|\right)^{-1/2}.
\]
Fix $a$ before integrating in $t$, so $D=|v_\perp|$ is fixed.
The bound holds uniformly over $|u-tT|\le R_1$, and the remaining
singular factor has a uniform integral. Indeed, for $x=D/(2T)$,
\[
 \int_1^2\rho(t)
 \left(\frac{R_2}{T}+\left|1-\frac{x}{t}\right|\right)^{-1/2}dt
 \le\sqrt2\|\rho\|_\infty\int_1^2|t-x|^{-1/2}dt\le C.
\]
The last constant is independent of $x$, including tangencies at
or outside the endpoints of the averaging interval. Thus the averaged
angular measure is $O(R_2/D)$ for $D\le T$, and $O(R_2/T)$
for $T\le D\le5T$. If $m>T$ but $D<T$, the slab comparison
$D\asymp m$ gives the latter bound as well. Multiplying by the
slab probability, radial area $O(TR_1)$, and slice length $O(R_1)$
now proves
\begin{equation}\label{eq:overlap}
 \mathbb E\operatorname{Vol}(\mathcal T_{R_1}\cap
                  (\mathcal T_{R_2}+v))\lesssim
 \begin{cases}
 TR_1^2,& |v|\le C_1R_2,\\
 TR_1^2R_2^2/|v|^2,& C_1R_2<|v|\le T,\\
 R_1^2R_2^2/T,& T<|v|\le5T,\\
 0,& |v|>5T.
 \end{cases}
\end{equation}
This argument is used only for thin tubes. Fix a small absolute
$r_*>0$ so that the enlarged tube radius $C_*Tr+6$ used below
is at most $\epsilon_0T$ whenever $r<r_*$ and $T$ is sufficiently
large. For $r\ge r_*$ the trivial overlap bound suffices, since
$r^{-1}\le r_*^{-2}r$.

For a compactly supported coefficient $f$, the squared HS norm equals,
up to Fourier normalization,
\[
 \iint\frac{1_{A_s}(\xi)1_{A_r}(\eta)}
 {|d(\xi)||d(\eta)|}|\widehat f(\xi-\eta)|^2\,d\xi\,d\eta.
\]
Blur using $f=\chi f$ as in Lemma~\ref{lem:cube-summation}, then
apply its second formula with
$w_1=1_{A_s}/|d|$, $w_2=1_{A_r}/|d|$, and
$\mu_1=C/(T^2s)$, $\mu_2=C/(T^2r)$. The inner labels have exactly
these cube-mass bounds by the normal integral above. The cube unions
are contained in tubes enlarged by their diameter; for the coarse
ball one also enlarges its radius by an absolute factor. Consequently
the squared HS norm is at most $C\int|\widehat f(z)|^2I(z)\,dz$, with
\[
 I(z)\lesssim\frac1{T^4sr}\int W(v-z)
 \operatorname{Vol}(\mathcal T_{C_*Ts+6}\cap
                    (\mathcal T_{C_*Tr+6}+v))\,dv.
\]
Here $C_*$ is a fixed constant large enough also to contain the
coarse ball $|\xi|\le4T$ when its label is $1$; all radii are comparable to $Ts$ or $Tr$. Both singular weights are
blurred; their unblurred convolution can diverge at zero.

Let $J_{s,r}(v)$ denote the
averaged overlap divided by $T^4sr$, before convolution by $W$.
For thin $r$, the enlarged radius $R_2=C_*Tr+6$ is comparable
to $Tr$, since $Tr\ge1$. In the first range of \eqref{eq:overlap},
$\langle v\rangle^2\lesssim(Tr)^2$, and hence
\[
 J_{s,r}(v)\langle v\rangle^2
 \lesssim\frac{s}{Tr}(Tr)^2=Tsr.
\]
In the second range, $|v|\gtrsim Tr\ge1$, so the bound
$Tsr/|v|^2$ has the same consequence. In the third range,
$|v|\asymp T$, and $(sr/T)\langle v\rangle^2\lesssim Tsr$.
In the fourth range the overlap is zero. Thus
$J_{s,r}(v)\lesssim Tsr\langle v\rangle^{-2}$ everywhere
for thin $r$.
For coarse $r\ge r_*$, the trivial volume bound gives
$J_{s,r}(v)\lesssim s/(Tr)$. All enlarged untranslated tubes lie in a ball
of radius $C'T$, so their intersection is empty for $|v|>2C'T$.
On the remaining support,
\[
 J_{s,r}(v)\langle v\rangle^2
 \lesssim\frac{s}{Tr}T^2=\frac{Ts}{r}
 \le r_*^{-2}Tsr.
\]
Schwartz convolution preserves this envelope:
\begin{equation}\label{eq:blurred-overlap-envelope}
 \mathbb E I(z)\lesssim Tsr\int W(v-z)\langle v\rangle^{-2}\,dv
             \lesssim Tsr\langle z\rangle^{-2}.
\end{equation}
For $|z|\ge2$, split at $|v-z|=|z|/2$. On the first region,
$\langle v\rangle^{-2}\lesssim\langle z\rangle^{-2}$.
On the second, take $W$ with decay exponent $M_0>5$ and use
$W(v-z)\lesssim\langle z\rangle^{-2}
\langle v-z\rangle^{-(M_0-2)}$; the latter weight is integrable.
For bounded $z$ the assertion follows from integrability of $W$.
Apply \eqref{eq:blurred-overlap-envelope} directly to
$f=V=\Delta\widetilde h$. Plancherel and the fixed low pass give
\[
 \mathbb E\|P_sAM_VAP_r\|_{\mathrm{HS}}^2
 \lesssim Tsr\int\langle z\rangle^{-2}|\widehat V(z)|^2\,dz
 \le CTsr\|\nabla\widetilde h\|_2^2
 \lesssim T^{3-2\alpha}sr.
\]
Indeed $\widetilde h=\chi_1 P_{\le20T}h$. The block below frequency
one has bounded $H^1$ norm. Differentiating the smooth cutoff and summing
$\|\nabla P_Mh\|_2\lesssim M^{1-\alpha}$ over dyadic $M\le40T$
shows $\|\nabla\widetilde h\|_2\lesssim T^{1-\alpha}$.
This proves \eqref{eq:volume-hs}.

For the incident estimate, coarse finite labels $s\ge r_*$ need
no incidence gain. The unit-cube argument already gives
\[
 \|P_sAM_VH\|_{\mathrm{HS}}^2
 \lesssim (Ts)^{-1}\|V\|_2^2
 \lesssim T^{3-2\alpha}s^{-1}
 \lesssim_{r_*}T^{3-2\alpha}s.
\]
Now let $s<r_*$ and $m=|v|$. Membership of $\tau b+v$ in
an enlarged width-$Ts$ tube first implies $|a\cdot v|\lesssim Ts$.
Writing $u=(a\cdot v)/m$, squaring the radial condition gives
\[
 \left|\sqrt{1-u^2}\cos\theta+
                   \frac{m(1-u^2)}{2tT}\right|\lesssim Ts/m.
\]
Here $|\tau b+v_\perp|+\tau\asymp T$ by thinness. Moreover
$mu^2/(2tT)\lesssim Ts^2/m\le Ts/m$, so replacing $1-u^2$
in the second summand by one is justified. Thus
\[
 |a\cdot v|\lesssim Ts,\qquad
 \left|\sqrt{1-u^2}\cos\theta+\frac{m}{2tT}\right|
        \lesssim Ts/m,\qquad u=(a\cdot v)/m.
\]
For $m\gg Ts$ the first event costs $O(Ts/m)$. If $m\le T/2$ the
second costs the same by angular transversality; if $m>T/2$, hold
$a,b$ fixed and integrate in $t$, using
$|\partial_t(m/(2tT))|=m/(2Tt^2)\gtrsim1$.
Thus, including $m\lesssim Ts$,
\[
 \mathbb P_{a,b,t}(\tau b+v\in\mathcal T_{CTs})
       \lesssim\min(1,(Ts)^2/\langle v\rangle^2).
\]
To pass from this incidence statement to the source norm, the
continuous Fourier-kernel formula is
\[
 \|P_sAM_fH\|_{\mathrm{HS}}^2
 =c\tau\int_{S^1(a^\perp)}\int
       \frac{1_{A_s}(\xi)}{|d(\xi)|}
       |\widehat f(\xi-\tau b)|^2\,d\xi\,d\sigma(b).
\]
After blurring $|\widehat f|^2$, the first cube-sum formula gives,
for each $b,z$,
\begin{align*}
 \int\frac{1_{A_s}(\xi)}{|d(\xi)|}W(\xi-\tau b-z)\,d\xi
 &\lesssim\frac1{T^2s}\sum_{m\in\mathcal I_s}W(m-\tau b-z)\\
 &\lesssim\frac1{T^2s}\int W(v-z)1_{U_s}(\tau b+v)\,dv.
\end{align*}
Here $U_s$ is the occupied cube union; the last line replaces centers
by integration over $U_s$ and sets $v=x-\tau b$. Put
$\mu_s(v)=\int_{S^1(a^\perp)}1_{U_s}(\tau b+v)\,d\sigma(b)$.
Since $U_s\subset\mathcal T_{CTs}$ and $Ts\ge1$, the incidence
bound also applies to $\mu_s$. We obtain
\begin{equation}\label{eq:incident-blur}
 \|P_sAM_fH\|_{\mathrm{HS}}^2
 \lesssim\frac1{Ts}\int|\widehat f(z)|^2
                    \int W(v-z)\mu_s(v)\,dv\,dz.
\end{equation}
The deterministic bound $\mu_s\lesssim1$ proves the unaveraged
estimate used for coarse shells. Averaging instead gives
$\mathbb E\mu_s(v)\lesssim(Ts)^2\langle v\rangle^{-2}$.
By the already proved convolution bound in
\eqref{eq:blurred-overlap-envelope}, with $f=V$ fixed independently
of $a,t$,
\[
 \mathbb E\|P_sAM_VH\|_{\mathrm{HS}}^2
 \lesssim Ts\int\langle z\rangle^{-2}|\widehat V(z)|^2\,dz
 \lesssim Ts\|\nabla\widetilde h\|_2^2
 \lesssim T^{3-2\alpha}s.
\]
On the high block, $\|A\|\lesssim T^{-1}$ gives the bound
$T^{-1}\|V\|_2^2\lesssim T^{3-2\alpha}$.
\end{proof}

\subsection{Sources and the partial inverse}
Put $u=\widetilde h$, $q=P_{>N}h$, $e=(1-\chi_1)P_{\le N}h$,
$r=h-u=q+e$, $\eta=e^{2r}-1$, and $R_2=e^{2r}-1-2r$.
With the linear source defined in Proposition~\ref{prop:retained-trace},
the exact decomposition $S=S_\ell+S_n$ has remainder
\begin{align}\label{eq:nonlinear-source}
 (S_nc,v)={}&\int(1+\eta)|\nabla u|^2Hc\,Av
 -\int\eta\nabla u\cdot(Hc\,D_-Av+Av\,D_+Hc)\notag\\
 &+\int R_2D_+Hc\cdot D_-Av
   +\int2eD_+Hc\cdot D_-Av.
\end{align}
All integrals are over space. The term $2e$ is the spatial-cutoff
error; no rough coefficient is differentiated.

\begin{lemma}[Source bounds with free derivatives]\label{lem:source-derivatives}
For $i,j\in\{0,1\}$, let $D^i$ and $D^j$ denote either the identity
or one coordinate of $D_+$ or $D_-$. For a coefficient $f$ independent
of the incident variable $b$, define
\[
 (U_{ij}(f)c,v)=\int f(x)(D^iHc)(x)(D^jAv)(x)\,dx.
\]
Set $F_2=\|\langle x\rangle^2f\|_2$ and
$F_\infty=\|\langle x\rangle^4f\|_\infty$. Then
\begin{align}\label{eq:free-derivative-source}
 \|P_sU_{ij}(f)\|_{\mathrm{HS}}
   &\lesssim T^{i+j-1/2}\lambda_s^{-1/2}F_2,\notag\\
 \|P_sU_{ij}(f)\|_{\mathrm{op}}
   &\lesssim T^{i+j-1}\lambda_s^{-1/2}F_\infty.
\end{align}
For fixed compact support the weights can be omitted, with a change
of constant. On the high block the HS bound holds with $\|f\|_2$
and the operator bound with $\|\langle x\rangle^2f\|_\infty$.
Finite vector or tensor contractions obey the sum of these bounds.
\end{lemma}
\begin{proof}
The $b$-column of $H$ is $\tau^{1/2}e^{i\tau b\cdot x}$.
Applying $D^i$ multiplies it by a scalar $p_i(b)$ with
$|p_i(b)|\le CT^i$. Thus the $b$-column of $P_sU_{ij}(f)$ is
\[
 \tau^{1/2}p_i(b)P_s(D^jA)^{\mathsf T}
                         (f e^{i\tau b\cdot x}).
\]
Duality in \eqref{eq:shell-local} bounds its $L^2$ norm by
$CT^{i+j-1/2}\lambda_s^{-1/2}F_2$, uniformly in $b$.
Integration over $b$ proves the HS estimate, including the inner
shell through \eqref{eq:shell-local}. Cauchy--Schwarz gives
\begin{align*}
 |(P_sU_{ij}(f)c,v)|
 &\le F_\infty\|\langle x\rangle^{-2}D^iHc\|_2
                \|\langle x\rangle^{-2}D^jAP_sv\|_2\\
 &\lesssim F_\infty T^{i+j-1}\lambda_s^{-1/2}\|c\|_2\|v\|_2.
\end{align*}
On $|\xi|>4T$, the undifferentiated multiplier satisfies
$|A|\lesssim T^{-1}$ and a once-differentiated multiplier satisfies
$|D^jA|\lesssim1$ for $j=1$. Plancherel therefore proves the same
column estimate without a spatial weight on $f$; in the operator
estimate only the incident factor needs localization, leaving the
weight $\langle x\rangle^2$ on $f$. Approximation extends these bounds to the stated coefficient spaces.
\end{proof}

Table~\ref{tab:source-coefficients} lists the terms of
\eqref{eq:nonlinear-source}; $i$ counts incident derivatives and $j$
output derivatives. Its bounds follow from
$\|r\|_\infty\lesssim T^{-\alpha}$,
$\|\nabla u\|_\infty\lesssim T^{1-\alpha}$, Taylor's formula, and
compact support. The separated cutoff gives rapid weighted decay of $e$.

\begin{table}[htbp]
\centering
\caption{Nonlinear source coefficients, with $k\in\{1,2,3\}$ and arbitrary $m>0$.}
\label{tab:source-coefficients}
\smallskip
\renewcommand{\arraystretch}{1.12}
\begin{tabular}{lccc}
\hline
Coefficient $f$ & Incident $i$ & Output $j$ & $F_2+F_\infty$\\
\hline
$(1+\eta)|\nabla u|^2$ & $0$ & $0$ & $O(T^{2-2\alpha})$\\
$-\eta\partial_k u$ & $0$ & $1$ & $O(T^{1-2\alpha})$\\
$-\eta\partial_k u$ & $1$ & $0$ & $O(T^{1-2\alpha})$\\
$R_2$ & $1$ & $1$ & $O(T^{-2\alpha})$\\
$2e$ & $1$ & $1$ & $O(T^{-m})$\\
\hline
\end{tabular}
\end{table}

In each non-negligible row the HS exponent is
$(i+j-1/2)+(2-i-j-2\alpha)=3/2-2\alpha$ and the operator
exponent is $1-2\alpha$. The linear $\Delta u$ row has $(i,j)=(0,0)$
and coefficient size $T^{2-\alpha}$; its averaged HS estimate is
Lemma~\ref{lem:tube-volume}, while the source lemma gives its operator
bound. For the linear tail, $(i,j)=(1,1)$ and $f=2q$.
Multiplication of an incident column by $q$ has Fourier support in
$|\xi|\ge N-\tau\ge18T$, so only the high block remains.
The sharper high-block bounds use
$\|q\|_2+\|\langle x\rangle^2q\|_\infty\lesssim T^{-\alpha}$
and give HS norm $CT^{3/2-\alpha}$ and operator norm $CT^{1-\alpha}$.
Consequently
\begin{align}\label{eq:source-bounds}
 \mathbb E\|P_sS_\ell\|_{\mathrm{HS}}^2
   &\lesssim T^{3-2\alpha}\lambda_s,&
 \|P_sS_\ell\|_{\mathrm{op}}
   &\lesssim T^{1-\alpha}\lambda_s^{-1/2},\notag\\
 \|P_sS_n\|_{\mathrm{HS}}
   &\lesssim T^{3/2-2\alpha}\lambda_s^{-1/2},&
 \|P_sS_n\|_{\mathrm{op}}
   &\lesssim T^{1-2\alpha}\lambda_s^{-1/2}.
\end{align}
Orthogonality of the output shells, followed by
$\sum_s\lambda_s^{-1}\lesssim T$, gives
$\|S_n\|_{\mathrm{HS}}^2\lesssim T^{4-4\alpha}$ deterministically.
Likewise $\sum_s\lambda_s\lesssim1$ gives
$\|S_\ell\|_{L^2(\nu;\mathrm{HS})}\lesssim T^{3/2-\alpha}$.

Write $K=K_\Delta+K_{\rm tail}+K_r$, with the first two terms
obtained by replacing $Hc$ by $Az$ in the linear pairing above.
Localization gives
\begin{align}\label{eq:deterministic-blocks}
 \|P_s(K_\Delta+K_{\rm tail})P_r\|_{\mathrm{op}}
 &\lesssim T^{-\alpha}(\lambda_s\lambda_r)^{-1/2},\notag\\
 \|K_r\|_{\mathrm{op}}\lesssim T^{1-2\alpha},\quad
 \|K_{\rm tail}\|_{\mathrm{op}}&\lesssim T^{1/2-\alpha}.
\end{align}
For the last assertion split at $|\xi|=4T$. The low--low tail
pairing vanishes because its product spectrum is in $|\xi|\le8T<N$.
In every other pairing at least one differentiated $A$ is bounded
without localization, while the other has localized norm $O(T^{1/2})$;
the coefficient $q$ is $O(T^{-\alpha})$ with weights.
For $K_r$, apply \eqref{eq:shell-local} globally: $A$ has localized
norm $T^{-1/2}$ and $D_\pm A$ has norm $T^{1/2}$, so the zero-,
one-, and two-derivative coefficient bounds each give $T^{1-2\alpha}$.

Choose a sufficiently large fixed $C_0$ and set
$\Lambda=C_0L^2T^{-2\alpha}$. For large $T$ all pairs $sr\le\Lambda$
lie in the thin finite shells. Define
\[
 B=\sum_{sr\le\Lambda}P_sK_\Delta P_r,\quad
 P_n=\sum_{s\le T\Lambda}P_s,\quad
 Q=1_{[-1/5,1/5]}(B),\quad
 K'=K-B+BQ.
\]
The real coefficient, positive multiplier $A$, and symmetric selection
of pairs make $B$ self-adjoint. Moreover
\begin{equation}\label{eq:bad-columns}
 B=P_nBP_n,\quad BQ=P_nBQP_n,\quad\|BQ\|\le1/5,\quad
 d:=\operatorname{rank}(I-Q)\le25\|B\|_{\mathrm{HS}}^2.
\end{equation}
The spectral projection commutes with $P_n$; no commutation with
$R_\pm$ is asserted or needed. The complementary finite $K_\Delta$ blocks
have total norm $\lesssim LT^{-\alpha}\Lambda^{-1/2}$: summing
$(sr)^{-1/2}$ over dyadic products $sr>\Lambda$ gives
$O(L\Lambda^{-1/2})$. Blocks with at least one high label are not
selected into $B$. Their total norm is
\[
 \sum_{\max(s,r)=\infty}\|P_sK_\Delta P_r\|
 \lesssim T^{-\alpha}
       \left(1+2\sum_{s<\infty}s^{-1/2}\right)
 \lesssim T^{1/2-\alpha}=o(1).
\]
By choosing $C_0$ large, then $T$ large,
\eqref{eq:deterministic-blocks} gives $\|K-B\|\le1/10$ and
$\|K'\|\le3/10$. Thus the inverses $(T'_{j,\pm})^{-1}$ of
Section~\ref{sec:identity} have norm at most $10/7$.
Orthogonality of ordered HS blocks and
$\sum_{sr\le\Lambda}sr\lesssim L\Lambda$ give
\begin{equation}\label{eq:rank-average}
 \mathbb E d\lesssim L^5T^{3-4\alpha},\qquad
 \mathbb E\|P_nS_\ell\|_{\mathrm{HS}}^2
        \lesssim L^2T^{4-4\alpha}.
\end{equation}

\begin{lemma}[Sources aligned with the modified inverse]\label{lem:aligned-sources}
For either sign and either choice $S_\bullet=S_\ell,S_n$,
\begin{equation}\label{eq:aligned}
 \|K'RS_\bullet\|_{L^2(\nu;\mathrm{HS})}
 +\|S_{\bullet,-}^{\mathsf T}RK'\|_{L^2(\nu;\mathrm{HS})}
       \lesssim L^CT^{2-2\alpha},
\end{equation}
where in the second term signs are those of the corresponding
transposed product in \eqref{eq:projected}.
\end{lemma}
\begin{proof}
Set $C_b=K_\Delta+K_{\rm tail}-B$ and
$Y=\sum_s\lambda_s^{-1/2}\|P_sS_\ell\|_{\mathrm{HS}}$.
Minkowski and \eqref{eq:source-bounds} give
\[
 \|Y\|_{L^2(\nu)}
 \le\sum_s\lambda_s^{-1/2}
           \|P_sS_\ell\|_{L^2(\nu;\mathrm{HS})}
 \lesssim LT^{3/2-\alpha}.
\]
The blocks of $C_b$ either coincide with those of
$K_\Delta+K_{\rm tail}$ or are zero: a removed block has two finite
near labels, between which $K_{\rm tail}$ vanishes by frequency
separation. Since $R$ preserves shells, orthogonality of output
blocks and \eqref{eq:deterministic-blocks} imply pointwise
\begin{align*}
 \|C_bRS_\ell\|_{\mathrm{HS}}^2
 &=\sum_r\|P_rC_bRS_\ell\|_{\mathrm{HS}}^2\\
 &\le\sum_r\left(\sum_s
       CT^{-\alpha}(\lambda_r\lambda_s)^{-1/2}
                         \|P_sS_\ell\|_{\mathrm{HS}}\right)^2\\
 &\lesssim T^{1-2\alpha}Y^2.
\end{align*}
Thus $\|C_bRS_\ell\|_{L^2(\mathrm{HS})}\lesssim
LT^{2-2\alpha}$. For the two other parts of
$K'=C_b+K_r+BQ$, use
\begin{align*}
 \|K_rRS_\ell\|_{L^2(\mathrm{HS})}
 &\lesssim T^{1-2\alpha}T^{3/2-\alpha}
   =T^{5/2-3\alpha}\le T^{2-2\alpha},\\
 \|BQRS_\ell\|_{L^2(\mathrm{HS})}
 &\le\tfrac15\|P_nRS_\ell\|_{L^2(\mathrm{HS})}
  =\tfrac15\|P_nS_\ell\|_{L^2(\mathrm{HS})}
  \lesssim LT^{2-2\alpha}.
\end{align*}
The first inequality uses $\alpha>1/2$; the second uses
$BQ=P_nBQP_n$, commutation of $P_n$ with the unitary $R$, and
\eqref{eq:rank-average}. For the nonlinear source,
$\|K'RS_n\|_{\mathrm{HS}}\le(3/10)\|S_n\|_{\mathrm{HS}}
\lesssim T^{2-2\alpha}$ pointwise. Finally, the bilinear transpose
preserves HS norm, $(K'_+)^{\mathsf T}=K'_-$, and
$R_+^{\mathsf T}=R_-$. Transposing the left-aligned product therefore
reduces it to the right-aligned estimate with the reversed sign.
This proves both orientations without commuting $Q$ with $R$.
\end{proof}

\subsection{Removing the incident constraints}
To specify exactly what is uncompressed, set
\[
 Z_1=S_{1,-}^{\mathsf T}(T'_{1,+})^{-1}S_{1,+},\qquad
 Z_2=\big(S_{2,+}^{\mathsf T}(T'_{2,-})^{-1}S_{2,-}\big)^{\mathsf T},
\]
and use $X_1,X_2$ from Proposition~\ref{prop:retained-trace}. Define
$\mathcal A_T=\mathcal D-X_1+X_2$ and the compression map
$\mathcal C F=\overline\Pi_2F\Pi_1$. Its compressed remainder is
\[
 \mathcal M=\mathcal C\big[-(Z_1-X_1)+(Z_2-X_2)\big].
\]
The exact identity \eqref{eq:projected} gives
$\mathcal C\mathcal A_T=-\mathcal M$, hence the master identity
\begin{equation}\label{eq:retained-master}
 \mathcal A_T=-\mathcal M+(I-\mathcal C)\mathcal D
                    -(I-\mathcal C)X_1+(I-\mathcal C)X_2.
\end{equation}
The mixed and nonlinear sources stay inside $\mathcal M$; only
$\mathcal D,X_1,X_2$ are uncompressed.

The noncommutative resolvent identity is
\begin{equation}\label{eq:two-insertions}
 (J+K')^{-1}=R-RK'R+RK'(J+K')^{-1}K'R.
\end{equation}
We apply it inside the exact compressed identity
\eqref{eq:projected}. Compression is contractive in trace norm.
The basic ideal inequality $\|UVW\|_1\le
\|U\|_{\mathrm{HS}}\|V\|_{\mathrm{op}}\|W\|_{\mathrm{HS}}$
and Cauchy--Schwarz in $\nu$ give, for any endpoints
$S_{\bullet},S_{\circ}\in\{S_\ell,S_n\}$,
\begin{align*}
 &\mathbb E\|S_{\bullet,-}^{\mathsf T}RK'
                  (J+K')^{-1}K'RS_{\circ,+}\|_1\\
 &\qquad\le2\|S_{\bullet,-}^{\mathsf T}RK'\|_{L^2(\mathrm{HS})}
                \|K'RS_{\circ,+}\|_{L^2(\mathrm{HS})}
 \lesssim L^CT^{4-4\alpha}.
\end{align*}
For one insertion with a nonlinear left endpoint, the same inequality
bounds the average by
$\|S_{n,-}\|_{L^2(\mathrm{HS})}
\|K'RS_{\circ,+}\|_{L^2(\mathrm{HS})}
\lesssim L^CT^{4-4\alpha}$; a nonlinear right endpoint uses the
left-aligned estimate instead. For two linear endpoints decompose
$K'=C_b+K_r+BQ$ as in Lemma~\ref{lem:aligned-sources}. Inserting
shells on both sides of $C_b$ and using its block estimate gives
\begin{align*}
 \mathbb E\|S_{\ell,-}^{\mathsf T}RC_bRS_{\ell,+}\|_1
 &\lesssim T^{-\alpha}\mathbb E(Y_-Y_+)
 \lesssim L^2T^{3-3\alpha},\\
 \mathbb E\|S_{\ell,-}^{\mathsf T}RK_rRS_{\ell,+}\|_1
 &\lesssim T^{1-2\alpha}
       \|S_{\ell,-}\|_{L^2(\mathrm{HS})}
       \|S_{\ell,+}\|_{L^2(\mathrm{HS})}
 \lesssim T^{4-4\alpha},\\
 \mathbb E\|S_{\ell,-}^{\mathsf T}RBQRS_{\ell,+}\|_1
 &\lesssim\|P_nS_{\ell,-}\|_{L^2(\mathrm{HS})}
             \|P_nS_{\ell,+}\|_{L^2(\mathrm{HS})}
 \lesssim L^2T^{4-4\alpha}.
\end{align*}
The last line uses both supports of $BQ$.

With zero insertions the mixed estimate must be diagonal in shells:
\begin{align}\label{eq:mixed-diagonal}
 \mathbb E\|S_{\ell,-}^{\mathsf T}RS_{n,+}\|_1
 &\le\sum_s
 (\mathbb E\|P_sS_{\ell,-}\|_{\mathrm{HS}}^2)^{1/2}
       \sup_{a,t}\|P_sS_{n,+}\|_{\mathrm{HS}}\notag\\
 &\lesssim LT^{3-3\alpha}.
\end{align}
This uses $P_s^{\mathsf T}=P_s$ and $RP_s=P_sR$. The reverse mixed
orientation has the same bound. For two nonlinear endpoints the
ideal inequality gives
$\mathbb E\|S_{n,-}^{\mathsf T}RS_{n,+}\|_1
\le\|S_{n,-}\|_{L^2(\mathrm{HS})}\|S_{n,+}\|_{L^2(\mathrm{HS})}
\lesssim T^{4-4\alpha}$. A global mixed product would give only
$T^{7/2-3\alpha}$ before normalization and is insufficient here.
Together these estimates give $\mathbb E\|\mathcal M\|_1\lesssim L^CT^{4-4\alpha}$.

For the quadratic-source projection loss, treat
$X=S_{\ell,-}^{\mathsf T}RS_{\ell,+}=\sum_sX_s$.
With the same map $\mathcal C$, let $d$ now denote
the sum of the two discarded ranks. Trace contraction and
\eqref{eq:source-bounds} give
$\mathbb E\|X_s-\mathcal C X_s\|_1\lesssim
T^{3-2\alpha}\lambda_s$. Alternatively the loss has rank at most
$d$ and norm at most $CT^{2-2\alpha}/\lambda_s$, giving
\begin{equation}\label{eq:uncompression}
 \mathbb E\|X_s-\mathcal C X_s\|_1
 \lesssim\min\{T^{3-2\alpha}\lambda_s,
                 L^CT^{5-6\alpha}/\lambda_s\}.
\end{equation}
Set $u=T^{1-2\alpha}$, which lies between $T^{-1}$ and one.
The finite dyadic sums in \eqref{eq:uncompression} satisfy
\begin{align*}
 T^{3-2\alpha}\sum_{s\le u}s
   &\lesssim T^{3-2\alpha}u=T^{4-4\alpha},\\
 L^CT^{5-6\alpha}\sum_{s>u}s^{-1}
   &\lesssim L^CT^{5-6\alpha}u^{-1}=L^CT^{4-4\alpha}.
\end{align*}
The high block satisfies the same bound using the second alternative,
since $T^{5-6\alpha}\le T^{4-4\alpha}$ for $\alpha>1/2$. Both bounds hold for the same compression, without independence.

The direct linear $q$ term vanishes because $|k|\le2\tau<N$.
Retaining the rapidly decaying linear cutoff term $e$ gives the exact
linear kernel
\[
 \tau\{\widehat{\Delta u}(-k)-|k|^2\widehat r(-k)\}
       =-\tau|k|^2\widehat h(-k),\qquad u+r=h.
\]
Denote this full linear operator by $Y_{\rm lin}$;
for the difference of conductivities its kernel contains $\widehat g$
in place of $\widehat h$. Averaging two incident points and the plane
orientation gives chord density proportional to
$[|k|^2\sqrt{4\tau^2-|k|^2}]^{-1}$ on $0<|k|<2\tau$.
This follows from $|b+b'|=2|\cos(\theta/2)|$ and division by the
three-dimensional radial Jacobian $|k|^2$. The incident normalization
contributes $\tau^2$, and
\[
 \int_1^2\rho(t)\frac{(tT)^2\,\mathbf1_{\{|k|<2tT\}}}
            {\sqrt{4t^2T^2-|k|^2}}\,dt\lesssim T.
\]
For the full linear difference this yields directly
\[
 \mathbb E\|Y_{\rm lin}\|_{\mathrm{HS}}^2
 \lesssim T\int_{|k|\le4T}|k|^2|\widehat g(k)|^2\,dk
 \lesssim T^{3-2\alpha}.
\]
The last step uses the dyadic $L^2$ bounds for compact $C^\alpha$ functions. For either discarded projection $P$, the inequality
$\|PY_{\rm lin}\|_1\le\sqrt{\operatorname{rank}P}
\|Y_{\rm lin}\|_{\mathrm{HS}}$ and Cauchy--Schwarz give
\[
 \mathbb E\|(I-\mathcal C)Y_{\rm lin}\|_1
 \lesssim(\mathbb E d)^{1/2}
           (\mathbb E\|Y_{\rm lin}\|_{\mathrm{HS}}^2)^{1/2}
 \lesssim L^CT^{(3-4\alpha+3-2\alpha)/2}
 =L^CT^{3-3\alpha}.
\]
Every remaining direct operator is nonlinear. The corresponding rows of
Table~\ref{tab:source-coefficients}, with the volume test factor replaced by $H$, have
operator norms at most
$T^{i+j}\|\langle x\rangle^4f\|_\infty
\lesssim T^{2-2\alpha}$, by the same localized Cauchy--Schwarz
argument as Lemma~\ref{lem:source-derivatives}. Their compression
loss is bounded by their operator norm times the discarded rank,
hence by $CT^{2-2\alpha}\mathbb E d\lesssim L^CT^{5-6\alpha}$.

With no insertion and two linear endpoints the product is exactly \(X_j\).
Table~\ref{tab:trace-errors} lists the errors after division by \(\tau\asymp T\).

\begin{table}[htbp]
\centering
\caption{Normalized trace errors. Bounds omit fixed powers of $L$.}
\label{tab:trace-errors}
\smallskip
\renewcommand{\arraystretch}{1.12}
\begin{tabular}{ll}
\hline
Contribution & Bound\\
\hline
Two insertions, or one with a nonlinear endpoint & $T^{3-4\alpha}$\\
One insertion, two linear endpoints & $T^{2-3\alpha}+T^{3-4\alpha}$\\
No insertion, mixed endpoints & $T^{2-3\alpha}$\\
No insertion, two nonlinear endpoints & $T^{3-4\alpha}$\\
Linear--linear source projection loss & $T^{3-4\alpha}$\\
Linear direct projection loss & $T^{2-3\alpha}$\\
Nonlinear direct projection loss & $T^{4-6\alpha}$\\
\hline
\end{tabular}
\end{table}

Since $2-3\alpha\le3-4\alpha$ for $\alpha<1$ and
$4-6\alpha\le3-4\alpha$ for $\alpha>1/2$, the total normalized
trace remainder is at most $CL^CT^{3-4\alpha}$. Pairing with any
bounded incident-space test multiplies this bound by its operator
norm, proving Proposition~\ref{prop:retained-trace}.

Section~\ref{sec:residue} now combines the direct kernel
\eqref{eq:direct-kernel} with all four linear-source pairings
($\Delta/\Delta$, $\Delta/\mathrm{tail}$, $\mathrm{tail}/\Delta$,
and $\mathrm{tail}/\mathrm{tail}$), keeping $N=20T$ fixed.
Lemma~\ref{lem:direct-higher} treats the remaining direct cubic and
higher terms separately from the trace error.

\section{Circular residues and the quadratic multiplier}
\label{sec:residue}

After Section~\ref{sec:shell}, the remaining quadratic expression is
the direct term minus the product of two linear sources.
Fixing its output frequency $k$ leaves a circle of incident directions
to average. This average cancels the high-frequency growth of the
separate terms: for $|\xi|\gg T$ their combined multiplier is bounded
by $|k|^2/2$, allowing both inputs to be estimated by their Hölder tails.
Throughout, $N=20T$ is fixed while $\tau=tT$, $1\leq t\leq2$.
Write $g=h_1-h_2$ and $w=h_1+h_2$.

\subsection{The residue identity and the spatial cutoff}

Use arc-length measure on each incident circle and probability measure
for $\mathbb E_a$ on $S^2$.  Conditional angular averages below are
probability averages.  Put $k=\tau(b_1+b_2)$, $\kappa=|k|$, and
\[
 R=(\tau^2-\kappa^2/4)^{1/2},\qquad
 \zeta_1=\tau(a+ib_1),\qquad \zeta_2=\tau(-a+ib_2).
\]
Thus $\zeta_j\cdot\zeta_j=0$, $\zeta_1+\zeta_2=ik$, and
$\zeta_1\cdot\zeta_2=-\kappa^2/2$.  For $k\ne0$ and a frequency $\xi$ set
\begin{equation}\label{eq:residue-variables}
 D_1=|\xi|^2,\quad D_2=|\xi+k|^2,\quad
 A=\xi\cdot(\xi+k),\quad B=\sqrt{D_1D_2},\quad
 v=|\xi-(\xi\cdot\widehat k)\widehat k|.
\end{equation}
In this section \(A\) and \(B\) are scalars. We write \(A_{a,\tau}\)
for the free Fourier multiplier from \eqref{eq:characteristic-symbol}.
Values on the null sets $vB=0$ and on the transition surfaces can be
chosen arbitrarily in the following integral formulas.

\begin{lemma}[Circular average]\label{lem:circle-residue}
Suppress the spatial cutoff and set $\ell=P_{\leq N}h$, $U=P_{>N}h$.
For each fixed $0<\kappa<2\tau$ and almost every $\xi$, the
conditional angular averages of the low--low kernel, the
\emph{grouped} high--high kernel, and the sum of the two ordered
mixed kernels in \eqref{eq:quadratic-kernel-table} are respectively
$Q_\tau$, $Q_\tau$, and $2Q_\tau$, where
\begin{equation}\label{eq:Q-residue}
 Q_\tau(k,\xi)=
 \begin{cases}
 A,&B+|A|<2(\tau+R)v,\\
 A-B,&B-A<2(\tau+R)v<B+A,\\
 A+B,&B+A<2(\tau+R)v<B-A.
 \end{cases}
\end{equation}
In particular,
\begin{equation}\label{eq:Q-properties}
 Q_\tau(k,-k-\xi)=Q_\tau(k,\xi),\qquad
 |Q_\tau(k,\xi)|\leq2|\xi||\xi+k|,
 \qquad \lim_{\tau\to\infty}Q_\tau(k,\xi)=A
\end{equation}
for almost every $\xi$, with $k\ne0$ fixed. Multiplication by the
respective Fourier factors gives absolutely convergent joint integrals.
\end{lemma}

\begin{proof}
Set $\eta=-k-\xi$ and
$X=2i\zeta_1\cdot\xi$, so the shifted free denominator is
$p=D_1-X$.  The Laplacian part of the linear source has Fourier factor
$-D_1\widehat\ell(\xi)$.  Integrating the tail form
$2U\zeta_1 e^{i\tau b_1\cdot x}\cdot(\nabla-\tau a)Av$ by parts
gives Fourier factor $-X\widehat U(\xi)$ because $\zeta_1^2=0$.
This distributional integration by parts is first tested on Schwartz
volume functions with Fourier support away from the characteristic
circle; the source-norm limits below extend it. The companion factors are
$-D_2\widehat\ell(\eta)$ and $-2i\zeta_2\cdot\eta\widehat U(\eta)$.
The bilinear composition $A_{a,\tau}J_{-a,\tau}A_{a,\tau}$ supplies
$1/d_{a,\tau}$ and hence precisely $1/p$ after the incident shift.

The direct quadratic coefficient is
\[
 |\nabla\ell|^2-2U\,ik\cdot\nabla\ell-\kappa^2U^2.
\]
Subtracting the source product gives the table below. For its mixed row,
relabel $\xi\leftrightarrow\eta$ in one ordered term so both multiply
$\widehat\ell(\eta)\widehat U(\xi)$. Their sum records the two cross
contributions needed to reconstruct the quadratic expression for $\ell+U$.
\begin{equation}\label{eq:quadratic-kernel-table}
\begin{array}{c|l}
 \text{Input pair(s)}&\text{Direct term minus source product}\\ \hline
 \ell,\ell&A-D_1D_2/p\\[2pt]
 U,U&\begin{aligned}
 &-\kappa^2-\frac{4(\zeta_2\cdot(\xi+k))(\zeta_1\cdot\xi)}p\\[-1pt]
 &\qquad=-\kappa^2+X+D_2-D_1D_2/p
 \end{aligned}\\[6pt]
 \ell,U\text{ and }U,\ell&
 2A-\displaystyle\frac{D_1D_2}{D_1-2i\zeta_1\cdot\xi}
     -\displaystyle\frac{D_1D_2}{D_1-2i\zeta_2\cdot\xi}.
\end{array}
\end{equation}
The high--high row uses $2i\zeta_2\cdot(\xi+k)=p-D_2$;
the direct cross term is counted once in the combined mixed row.

Parametrize $a\in S^1(k^\perp)$ by $z=e^{i\theta}$ and choose the
orientation of $\theta$ so that
\[
 p=A-2iw_0z-2iw_1z^{-1},\qquad
 w_0=\tfrac12(\tau+R)v,\quad w_1=\tfrac12(\tau-R)v.
\]
Since $B^2-A^2=\kappa^2v^2=16w_0w_1$, the two poles of
$1/(zp)$ are
\[
 z_-=\frac{A-B}{4iw_0},\qquad z_+=\frac{A+B}{4iw_0},
\]
with residues $1/B$ and $-1/B$, respectively.  Their modulus product
is $w_1/w_0<1$, so at least one pole is inside the unit circle.
Both are inside exactly when $4w_0>B+|A|$.  If just $z_-$ is
inside, the average of $p^{-1}$ is $1/B$; if just $z_+$ is inside,
it is $-1/B$.  Thus the average of the first row is
\eqref{eq:Q-residue}.  The average $\mathbb E_\theta X=-k\cdot\xi$
gives the same polynomial part $A$ in the second row.  Exchanging the
incident null vectors is an angular half-turn, so the third row has
average $2Q_\tau$.  Reversing the angular orientation treats the other
incident branch.

Since $A,B,v$ are invariant under $\xi\mapsto-k-\xi$, so is
$Q_\tau$. Reassembling $h=\ell+U$ and subtracting the two conductivities
therefore gives, with no additional factor of two,
\begin{equation}\label{eq:I-residue}
 I_\tau(k)=(2\pi)^{-3}\int_{\mathbb R^3}
 Q_\tau(k,\xi)\widehat w(-k-\xi)\widehat g(\xi)\,d\xi.
\end{equation}
The bound follows from $|A|\leq B$; for $v>0$ the first branch
eventually applies as $\tau\to\infty$.

\emph{Integrability and operator limits.} For a fixed incident frame,
\[
 p=|\xi|^2+2\tau b_1\cdot\xi-2i\tau a\cdot\xi.
\]
Its zero set is the circle in $a^\perp$ with center $-\tau b_1$
and radius $\tau$. There the real and imaginary gradients are
orthogonal, of length $2\tau$. The two normal coordinates give
the integrable singularity $\int_0^\epsilon r^{-1}r\,dr$;
scaling yields, uniformly in the frame and $T\leq\tau\leq2T$,
\begin{equation}\label{eq:residue-local-integrability}
 \int_{|\xi|\leq CT}|p|^{-1}\,d\xi\leq C_C T.
\end{equation}
For low--low inputs, $|\xi|,|\xi+k|\leq40T$, the Fourier factors
are bounded by $C\|h\|_1^2$, and \eqref{eq:residue-local-integrability}
controls the degree-four numerator:
\[
 \int\mathbb E_\theta
 \left|\left(A-\frac{D_1D_2}{p}\right)
       \widehat\ell(-k-\xi)\widehat\ell(\xi)\right|\,d\xi
 \leq CT^5\|h\|_1^2.
\]
For mixed inputs, $20T\leq|\xi|\leq44T$ and $|\xi+k|\leq40T$.
Both denominators obey the elliptic bound below, so the kernel is
$O(T^2)$ and gives the same $CT^5\|h\|_1^2$ integral bound.
For every $|\xi|\geq20T$ and $\kappa<2\tau$,
\[
 |X|/D_1\leq4\sqrt2/20<0.29,
 \qquad |p|\geq0.71D_1.
\]
Use the grouped high--high expression in the table. Since $\kappa<2\tau\leq4T$, $|\xi+k|\leq\frac65|\xi|$,
and $|\zeta_j|=\sqrt2\tau$, its absolute value is at most
\[
 16T^2+\frac{4|\zeta_1||\zeta_2|\,|\xi|\,|\xi+k|}
                  {0.71|\xi|^2}\leq72T^2.
\]
Cauchy--Schwarz therefore gives the high--high bound
\[
 \int\mathbb E_\theta
 \left|\left(-\kappa^2-
       \frac{4(\zeta_2\cdot(\xi+k))(\zeta_1\cdot\xi)}p\right)
       \widehat U(-k-\xi)\widehat U(\xi)\right|\,d\xi
 \leq CT^2\|\widehat U\|_2^2.
\]
These bounds, uniform in $k$ and the incident branch, justify Fubini
in $(\theta,\xi)$. The separately growing high--high pieces need not
be integrable and remain grouped until after angular integration.
The poles on the contour form the union of circles parametrized by
$\theta$, a smooth image of a two-dimensional torus in $\mathbb R^3$.
This null set requires no principal-value prescription.

To identify the source products in Section~\ref{sec:identity}, write
$\xi=y-\tau b$ and $\zeta_b=\tau(\pm a+ib)$. Up to Fourier
normalization, their kernels in output frequency $y$ and incident
direction $b$ are
\[
 -\tau^{1/2}|d_{a,\tau}(y)|^{-1/2}
       |\xi|^2\widehat f(\xi),\qquad
 -\tau^{1/2}|d_{a,\tau}(y)|^{-1/2}
       2i\zeta_b\cdot\xi\widehat U(\xi),
\]
where $f=\ell$, $u=\chi_1\ell$, or $e=\ell-u$. Using
\eqref{eq:residue-local-integrability} on $|\xi|\leq8T$ and
$|d_{a,\tau}(\xi+\tau b)|\geq c|\xi|^2$ outside gives
\begin{equation}\label{eq:residue-source-hs}
 \|S_{\Delta f}\|_{\rm HS}^2
 \leq C\tau\left(
 T\sup_{|\xi|\leq8T}|\xi|^4|\widehat f(\xi)|^2
       +\int |\xi|^2|\widehat f(\xi)|^2\,d\xi\right)<\infty.
\end{equation}
The norms are finite at fixed $T$, uniformly in $b$; the incident
circle has finite measure. The elliptic tail gives
\begin{equation}\label{eq:residue-tail-hs}
 \|S_U\|_{\rm HS}^2
 \leq C\tau\int_{S^1(a^\perp)}\int
        \frac{\tau^2|\xi|^2}{|\xi|^2}
                     |\widehat U(\xi)|^2\,d\xi\,d\sigma(b)
 \leq CT^3\|U\|_2^2.
\end{equation}

Let $C=C_{\epsilon,M}$ project onto output frequencies $|y|\leq M$
with $\operatorname{dist}(y,\Sigma_{a,\tau})\geq\epsilon$.
It is real, even, commutes with $R_\pm$, and
tends to the identity almost everywhere as $\epsilon\downarrow0$,
$M\uparrow\infty$. The preceding kernel bounds and dominated
convergence give $\|(I-C)S\|_{\rm HS}\to0$. For two linear
sources $S_-,S_+$ and $R=R_\pm$,
\begin{align*}
 &\|(CS_-)^{\mathsf T}R(CS_+)-S_-^{\mathsf T}RS_+\|_1\\
 &\quad\leq\|(I-C)S_-\|_{\rm HS}\|S_+\|_{\rm HS}
       +\|CS_-\|_{\rm HS}\|(I-C)S_+\|_{\rm HS}
       \longrightarrow0.
\end{align*}
The bounds are uniform in $a,\tau$ at fixed $T$, so the limit
also passes through their averages. Fourier composition and integration
by parts hold for the truncated kernels on the dense Schwartz class
above. The trace-norm and joint-integral limits therefore identify
the same operator product.
\end{proof}

We now restore the spatial cutoffs and test the retained operator.
Rotational invariance and the angle between $b_1,b_2$ give the
pushforward density
\begin{equation}\label{eq:chord-disintegration}
 \frac{2}{\kappa^2\sqrt{4\tau^2-\kappa^2}}\,dk,
 \qquad 0<\kappa<2\tau.
\end{equation}
Indeed its mass on the ball of radius $r$ is
$8\pi\arcsin(r/(2\tau))$, the mass of pairs with
$|\tau(b_1+b_2)|\leq r$.  Conditional on $k$, one averages uniformly
over $a\in S^1(k^\perp)$ and equally over
\[
 b_1^\pm=\frac{k}{2\tau}\pm \frac{R}{\tau}
 (a\times\widehat k),\qquad
 b_2^\pm=\frac{k}{2\tau}\mp \frac{R}{\tau}
 (a\times\widehat k).
\]
The two Herglotz kernels contribute $\tau^2$; division by $\tau$
turns \eqref{eq:chord-disintegration} into
$\kappa^{-2}c_\tau(k)\,dk$, where
\begin{equation}\label{eq:chord-weight}
 c_\tau(k)=(1-\kappa^2/(4\tau^2))^{-1/2}.
\end{equation}

With the spatial cutoffs in place, the retained operator splits by degree as
\[
 \mathcal A_T=\mathcal D-X_1+X_2
 =\mathcal L^{\rm lin}+\mathcal L^{\rm quad}+\mathcal D_{\geq3}.
\]
Here the linear part comes from the direct term alone. The quadratic
part includes the signed source products, and the last term collects
the direct remainder estimated in Lemma~\ref{lem:direct-higher}. We test these terms with
\(F_f=H_{a,\tau}^{\mathsf T}M_fH_{a,\tau}\).
\begin{corollary}[Tested linear and quadratic identities]
\label{cor:tested-identities}
With $N=20T$ and the spatial cutoffs of Section~\ref{sec:identity},
let $f\in\mathcal S(\mathbb R^3)$ have Fourier support in
$\{r_0\leq|k|\leq2K\}$, where $r_0>0$ and $T\geq10K$.
For $\tau\in[T,2T]$, with $I_\tau$ from \eqref{eq:I-residue}
and $c_\tau$ from \eqref{eq:chord-weight},
\begin{align}
 \tau^{-1}\mathbb E_a\langle\mathcal L^{\rm lin},F_f\rangle_{\rm HS}
 &=-\int c_\tau(k)\widehat g(-k)
                \overline{\widehat f(-k)}\,dk,
                \label{eq:linear-disintegrated}\\
 \tau^{-1}\mathbb E_a\langle\mathcal L^{\rm quad},F_f\rangle_{\rm HS}
 &=\int \frac{c_\tau(k)I_\tau(k)}{|k|^2}
                \overline{\widehat f(-k)}\,dk
       +\mathcal E_T(f),\label{eq:quadratic-disintegrated}\\
 |\mathcal E_T(f)|
 &\leq C_JT^{-J}\int \frac{ |\widehat f(k)|}{|k|^2}\,dk
 \leq C_JT^{-J}r_0^{-1/2}\|f\|_2.\label{eq:annular-cutoff-error}
\end{align}
The error bound holds for every $J>0$, with $C_J$ independent of
$r_0,K,T$.
\end{corollary}

\begin{proof}
The linear numerator is exact: $u=\widetilde h$ and $r=h-u$
are compactly supported, and
\begin{equation}\label{eq:exact-linear-numerator}
 \widehat{\Delta u}(-k)
       +2\zeta_1\cdot\zeta_2\widehat r(-k)
 =-|k|^2\bigl(\widehat u(-k)+\widehat r(-k)\bigr)
 =-|k|^2\widehat h(-k).
\end{equation}
Thus $\mathcal L^{\rm lin}(b_2,b_1)=-\tau|k|^2\widehat g(-k)$.
Disintegration gives \eqref{eq:linear-disintegrated} exactly;
Lemma~\ref{lem:circle-residue} gives \eqref{eq:quadratic-disintegrated}
once the spatial-cutoff error is bounded.
For the quadratic error, the support separation defining
$e=(1-\chi_1)P_{\leq N}h$ and the Schwartz low-pass kernel give
$\|\langle x\rangle^m\partial^\beta e\|_2+
\|\langle x\rangle^m\partial^\beta e\|_\infty=O_{m,\beta,J}(T^{-J})$.
Weighted $L^1$ derivative bounds and Fourier integration by parts yield
\begin{equation}\label{eq:cutoff-rapid-fourier}
 \sup_\xi\langle\xi\rangle^B|\widehat e(\xi)|
 \leq C_{A,B}T^{-A}
 \qquad\text{for every }A,B\geq0.
\end{equation}
Each replacement error has an $e$ factor at one input; the other
Fourier factors are uniformly bounded. Direct kernels have degree at
most two, and source numerators have degree at most four over one
free denominator. For $|k|\leq T/5$, their interior integrals satisfy
\[
 C_AT^{-A}\left(T^2\operatorname{Vol}(B(0,8T))
                +T^4\int_{|\xi|\leq8T}|p|^{-1}\,d\xi\right)
 \leq C_AT^{5-A}
\]
by \eqref{eq:residue-local-integrability}, uniformly in the angle
and for either incident denominator. On $|\xi|>8T$, both denominators
are at least $c|\xi|^2$ and $|-k-\xi|\geq(39/40)|\xi|$.
The kernel is then at most $C\langle\xi\rangle^2$, so
\eqref{eq:cutoff-rapid-fourier} bounds either exterior error, for $B>5$, by
\[
 C_{A,B}T^{-A}\int_{|\xi|>8T}
                  \langle\xi\rangle^{2-B}\,d\xi
 \leq C_{A,B}T^{-A}.
\]
This also proves absolute integrability with the spatial cutoff.
Choosing $A\geq J+5$ makes the numerator error $O_J(T^{-J})$
uniformly for $|k|\leq T/5$. Cauchy--Schwarz and
$\int_{|k|\geq r_0}|k|^{-4}\,dk=4\pi/r_0$ give
\eqref{eq:annular-cutoff-error}, sufficient for $r_0=K/2\geq1/2$
and each fixed test away from zero. No gap-independent $L^2$ bound
is asserted. Only the test is conjugated: the conductivity forms are
bilinear and the Hilbert--Schmidt pairing is Hermitian.
\end{proof}

\subsection{Smooth averaging and the cap estimate}

A smooth average in the radius $\tau$ removes the branch jump in
$Q_\tau$. On intermediate input scales $|\xi|\asymp M$, its
branch correction is supported in caps of aperture $\min(1,M/T)$. We let these caps
follow the direction of $k$ and expand in rescaled output coordinates
to obtain a uniform $L^\infty\times L^2$ estimate.

Fix $\rho\in C_c^\infty((1,2))$, $\rho\geq0$, $\int\rho=1$, and put
\begin{equation}\label{eq:averaged-quadratic}
\begin{aligned}
 \overline Q_T(k,\xi)&=\int_1^2\rho(t)c_{tT}(k)Q_{tT}(k,\xi)\,dt,\\
 \overline I_T(k)&=(2\pi)^{-3}\int\overline Q_T(k,\xi)
                 \widehat w(-k-\xi)\widehat g(\xi)\,d\xi.
\end{aligned}
\end{equation}

\begin{lemma}[Annular quadratic bound]\label{lem:quadratic-annulus}
Suppose $0<\alpha<1$, $h_j\in C_c^\alpha$, and
$\|P_Mg\|_2\leq C_bM^{-b}$ for dyadic $M\geq1$, where
$\alpha\leq b<2-\alpha$.  For dyadic $K\geq1$ and $T\geq10K$,
\begin{equation}\label{eq:quadratic-annulus-bound}
 \|\overline I_T\|_{L^2(K/2\leq|k|\leq2K)}
 \leq C_b\left(
 K^{2-2\alpha}+T^{2-\alpha-b}
 +K^{17/2-2\alpha}T^{-2}+K^{7/2}T^{-2\alpha}\right).
\end{equation}
\end{lemma}

\begin{proof}
Choose dyadic $M_{\max}\in[8T,16T)$. The exact partition
below separates low inputs ($|\xi|\leq16K$), intermediate bands,
and high inputs ($|\xi|\geq M_{\max}$):
\begin{equation}\label{eq:quadratic-partition}
 1=\psi_0\!\left(\frac{\xi}{8K}\right)
   +\sum_{\substack{M\text{ dyadic}\\16K\leq M\leq M_{\max}}}
          \psi_M(\xi)
   +\left(1-\psi_0\!\left(\frac{\xi}{M_{\max}}\right)\right).
\end{equation}

On the low piece the difference $Q_\tau-A$ is supported in
\[
 \Omega_k=\{\,|\xi|\leq16K:
 |\xi_\perp|\leq C K|\xi|/T\,\}.
\]
Indeed $B+|A|\leq CK|\xi|$ and $2(\tau+R)\geq cT$.
Its volume is at most $CK^5/T^2$, also when the stated aperture
exceeds one. The $A$ convolution is a product of gradients with a
bounded output multiplier; inserting a low pass on $w$ gives
\[
 \|\nabla P_{\leq CK}w\|_\infty
 \|\nabla P_{\leq16K}g\|_2\leq CK^{2-2\alpha}.
\]
For the cone term, compact support and the translation identity
$(e^{iy\cdot\xi}-1)\widehat h(\xi)
=\mathcal F[h(\,\cdot+y)-h](\xi)$, with
$y=\pi\xi/|\xi|^2$, give
$|\widehat h(\xi)|\leq C\langle\xi\rangle^{-\alpha}$.
Since $r\langle r\rangle^{-\alpha}$ is increasing,
\[
 |\xi||\xi+k|\,|\widehat w(-k-\xi)\widehat g(\xi)|
 \leq CK^{2-2\alpha}
\]
including near either zero frequency. Multiplication by the cone
volume and the square root of the output volume gives
$CK^{17/2-2\alpha}T^{-2}$.

For $m=|\xi|\geq8T$ in the output annulus, $\kappa\leq2K\leq T/5$.
Hence $A\geq m(m-\kappa)>0$ and, with $v$ as in
\eqref{eq:residue-variables},
\[
 2(\tau+R)v\leq8Tm
       <2m(m-\kappa)\leq A+B.
\]
Also $B-A\leq\sqrt{B^2-A^2}=\kappa v<2(\tau+R)v$ when
$v>0$.  Both defining inequalities for the second branch therefore
hold off the null set $v=0$, and
\begin{equation}\label{eq:high-Q-cancellation}
 Q_\tau=A-B
 =\tfrac12\bigl(|\xi+k|-|\xi|\bigr)^2-\tfrac12|k|^2,
 \qquad |Q_\tau|\leq\tfrac12|k|^2.
\end{equation}
Both inputs have frequency at least $cT$, so Cauchy--Schwarz with
their Hölder tails gives $CK^2T^{-2\alpha}$ pointwise and
$CK^{7/2}T^{-2\alpha}$ on the output annulus.

It remains to estimate a dyadic intermediate piece.  On its support,
$|\xi|\asymp M\geq8K$, so $A>0$ even on the enlarged output
annulus $K/3\leq|k|\leq3K$.  Set $S=A+B$ and define
\begin{equation}\label{eq:transition-threshold}
 \tau_*(k,\xi)=\frac{S}{4v}+\frac{|k|^2v}{4S},\qquad
 \Psi_T(k,\xi)=\int_1^2\rho(t)c_{tT}(k)
                    \mathbf1_{t<\tau_*(k,\xi)/T}\,dt.
\end{equation}
Take $\tau_*=+\infty$ at $v=0$. For $v>0$, $A>0$ gives
\[
 |k|^2v^2=B^2-A^2=S(B-A)<S^2,
 \qquad S>|k|v.
\]
Thus $B-A<|k|v<2(\tau+R)v$ and $S/(2v)>|k|/2$.
The increasing function $\tau+\sqrt{\tau^2-|k|^2/4}$ on
$\tau\geq|k|/2$ takes the value $S/(2v)$ exactly at $\tau_*$.
Hence $2(\tau+R)v<S$ if and only if $\tau<\tau_*$, and
\begin{equation}\label{eq:Q-transition}
 \overline Q_T=c_T(k)A-\Psi_T(k,\xi)B,
 \qquad c_T(k)=\int_1^2\rho(t)c_{tT}(k)\,dt.
\end{equation}
The $A$ term costs $CM^{1-\alpha}M^{1-b}$. For the second term
we need the same bound uniformly in the moving angular axis.

Put $\delta=\min(1,M/T)$.  Cover the output sphere
by caps $\Theta_\nu$ of radius $\delta$ and use a smooth partition
$\chi_\nu$ subordinate to them; every fixed enlargement of this
cover has bounded overlap. After Fourier expansion in one output
cap, the multiplier restricts the $L^2$ input to the corresponding
pair of enlarged antipodal caps. Bounded output overlap bounds the
squared norm of the sum by a sum of squared norms; Plancherel and
bounded input overlap then recombine these into one input norm.
The other factor stays in $L^\infty$, so no cap-count factor enters.

For $\delta\leq\delta_0$, with a fixed sufficiently small
$\delta_0>0$, fix the center $n$ of a cap and use coordinates
\[
 \begin{gathered}
 \xi=M(un+\delta v_0),\qquad k=Kr\omega,\qquad
 \omega=cn+\delta z,\\
 c=(1-\delta^2|z|^2)^{1/2},\qquad v_0,z\perp n.
 \end{gathered}
\]
Initially only $r,z$ lie in fixed bounded sets, while the full input
annulus gives $|u|\leq2$ and $|v_0|\leq2/\delta$.
Direct expansion, without freezing the axis $\omega$, gives
\begin{align}
 |\xi_\perp^{(\omega)}|^2&=\delta^2M^2 H,
 \label{eq:tilted-cap-H}\\
 H&=|v_0-uz|^2+2u(1-c)(z\cdot v_0)
                    -\delta^2(z\cdot v_0)^2.\notag
\end{align}
Write $q=un+\delta v_0$, $\lambda=K/M\leq1/16$, and
\[
 \mathcal S=|q|^2+\lambda r\omega\cdot q
                  +|q|\,|q+\lambda r\omega|.
\]
On the entire annulus $1/2\leq|q|\leq2$, the bounds
$\lambda r\leq3/16$ give fixed constants
$0<s_0\leq\mathcal S\leq s_1$ independently of $v_0$.
Since $\delta=M/T$ in this case,
\begin{equation}\label{eq:dimensionless-threshold}
 \frac{\tau_*}{T}=\frac{\mathcal S}{4\sqrt H}
       +\frac{\lambda^2\delta^2r^2\sqrt H}{4\mathcal S}.
\end{equation}
On the whole annulus, $\delta\sqrt H=v/M\leq2$ bounds the
second term independently of $v_0$:
\[
 0\leq\frac{\lambda^2\delta^2r^2\sqrt H}{4\mathcal S}
 \leq C\lambda^2\delta\leq\frac12
\]
after choosing the fixed $\delta_0$ sufficiently small.  Wherever
$\Psi_T\ne0$ and $H>0$ we have $\tau_*/T>1$, and hence
$\mathcal S/(4\sqrt H)\geq1/2$, so $\sqrt H\leq s_1/2$.
This bound also holds at $H=0$.  If $\mathsf P_n$ and
$\mathsf P_\omega$ denote orthogonal projections onto $n^\perp$
and $\omega^\perp$, respectively, then
\[
 \delta|v_0|=|\mathsf P_nq|
 \leq|\mathsf P_\omega q|+|q\cdot\omega|\,|\mathsf P_n\omega|
 \leq\delta\sqrt H+2\delta|z|.
\]
Hence $v_0$ is uniformly bounded on the support. Reducing
$\delta_0$ and using $u^2=|q|^2-\delta^2|v_0|^2$ gives
$|u|\asymp1$ on the two antipodal components and
$\sin\angle(k,\xi)\leq C\delta$. On the transition
$1\leq\tau_*/T\leq2$, the first term is at most $2$, so
\[
 s_0/8\leq\sqrt H\leq s_1/2.
\]
Thus all derivatives of \eqref{eq:dimensionless-threshold} in
$u,v_0,r,z$ are uniformly bounded on the transition. Near $H=0$,
$\Psi_T=c_T$; at the transition endpoints smoothness follows from
$\rho\in C_c^\infty((1,2))$. Derivatives of $c_{tT}(Kr\omega)$
are uniform because $K/T\leq1/10$. For $\delta\geq\delta_0$,
finitely many ordinary angular charts suffice: $v\asymp M$ on
transitions, and \eqref{eq:transition-threshold} gives the same
bounds, including on charts meeting an equator.

Multiply by a radial bump $\eta_0(r)$ equal to one on $1/2\leq r\leq2$
and supported in $1/3<r<3$.  Let $\Gamma_\nu$ be the portion of
this enlarged annulus on which the output chart containing
$\operatorname{supp}\chi_\nu$ is defined.  Fourier expansion in
the three real rescaled output coordinates, after a smooth extension
by zero and affine normalization to a fixed $2\pi$-periodic box,
gives, for $k\in\Gamma_\nu$,
\begin{equation}\label{eq:cap-fourier-expansion}
 \chi_\nu(\omega)\eta_0(r)\Psi_T(Kr\omega,\xi)
 =\sum_{m\in\mathbb Z^3}c_{m,\nu}(\xi)e^{i\phi_{m,\nu}(k)}.
\end{equation}
The phase $\phi_{m,\nu}(k)=m\cdot y_\nu(k)$ is real, so its
exponential has modulus one. Multiplication by $\mathbf1_{\Gamma_\nu}$
restricts the expansion to its output chart.
For $\xi$ in the input annulus, integration by parts in that box
proves, for every $J$,
\begin{equation}\label{eq:cap-coefficients}
 |c_{m,\nu}(\xi)|\leq C_J\langle m\rangle^{-J},\qquad
 \operatorname{supp}(c_{m,\nu}\psi_M)\subset
 \{\pm\widehat\xi\in C\Theta_\nu\}.
\end{equation}
Differentiating in the input coordinates also gives
\[
 |\partial_{\xi_\parallel}^{a}\partial_{\xi_\perp}^{\beta}
 (c_{m,\nu}(\xi)\widetilde\psi_M(\xi))|
 \leq C_{a,\beta,J}\langle m\rangle^{-J}
 M^{-a}(\delta M)^{-|\beta|}.
\]
Here the axes are those of the fixed center $n$, and
$\widetilde\psi_M$ is supported in $M/4<|\xi|<4M$ and equals
one on the input annulus.  The preceding proof applies on this
fixed enlargement as well: $|q|\geq1/4>\lambda r$ keeps
$\mathcal S$ bounded away from zero, and the global bound
$\delta\sqrt H\leq4$ replaces $2$, after a further fixed reduction
of $\delta_0$.  The derivative estimates follow by
differentiating \eqref{eq:dimensionless-threshold} before the
output integration by parts.  In the case $\delta\geq\delta_0$
all three input scales are comparable to $M$.

Choose an enlarged annular cutoff equal to one at every possible
$\eta=-k-\xi$ and put
\[
 \begin{gathered}
 f_{1,M}=|D|\widetilde P_Mw,\qquad f_{2,M}=|D|P_Mg,\\
 \|f_{1,M}\|_\infty\leq CM^{1-\alpha},\quad
 \|f_{2,M}\|_2\leq C_bM^{1-b}.
 \end{gathered}
\]
Let $T_{m,\nu}$ be the input multiplier with symbol $c_{m,\nu}$.
On each output cap the relevant Fourier expression is a sum of
$e^{i\phi_{m,\nu}(k)}\mathcal F[f_{1,M}(T_{m,\nu}f_{2,M})](-k)$.
For each fixed $m$, bounded output overlap, Plancherel, and then
bounded input overlap imply
\begin{align*}
 \left\|\sum_\nu\mathbf1_{\Gamma_\nu}(k)e^{i\phi_{m,\nu}(k)}
       \mathcal F[f_{1,M}(T_{m,\nu}f_{2,M})](-k)\right\|_2
 &\leq C\|f_{1,M}\|_\infty
        \left(\sum_\nu\|T_{m,\nu}f_{2,M}\|_2^2\right)^{1/2}\\
 &\leq C_J\langle m\rangle^{-J}
                 \|f_{1,M}\|_\infty\|f_{2,M}\|_2.
\end{align*}
Summing over $m$ with $J>3$ gives $C_bM^{2-\alpha-b}$, using
only $L^2$ boundedness of the angular input multipliers. Since
$b<2-\alpha$, the dyadic sum is $C_bT^{2-\alpha-b}$.
Together the four regions prove \eqref{eq:quadratic-annulus-bound}.
\end{proof}

\subsection{The positive test and the direct higher-order terms}

\begin{lemma}[Positive annular test]\label{lem:linear-positive}
Let $g_K=P_Kg$ and $F_K=H^{\mathsf T}M_{\Delta g_K}H$.
For $K\geq1$ and $T\geq10K$,
\begin{equation}\label{eq:positive-linear-test}
 \int_1^2\rho(t)\tau^{-1}\mathbb E_a
       \langle\mathcal L^{\rm lin},F_K\rangle_{\rm HS}\,dt
 \geq \frac{(2\pi)^3}{4}K^2\|g_K\|_2^2.
\end{equation}
Moreover $\|F_K\|_{\rm op}\leq CK^{2-\alpha}$.
\end{lemma}

\begin{proof}
Corollary~\ref{cor:tested-identities} with $f=\Delta g_K$ gives the integrand
$c_\tau(k)|k|^2\psi_K(k)|\widehat g(-k)|^2$.
The first low-pass term is one on $[K/2,K]$ and the second is
zero on $[K,2K]$, so $0\leq\psi_K^2\leq\psi_K\leq1$.
Since $c_\tau\geq1$ and $|k|^2\geq K^2/4$, Plancherel gives
\eqref{eq:positive-linear-test}. For the operator bound, combine
$\|\Delta g_K\|_\infty\leq CK^{2-\alpha}$ on a fixed ball with
the uniform local Herglotz estimate; outside the ball, support
separation and the Schwartz kernel of $P_K$ give summable cube tails.
\end{proof}

\begin{lemma}[Direct cubic and higher coefficients]\label{lem:direct-higher}
For dyadic \(K\ge1\), \(T\ge10K\) and \(1/2<\alpha<1\), the direct terms of degree at least three satisfy
\begin{equation}\label{eq:direct-higher-bound}
 \begin{aligned}
 \left|\int_1^2\rho(t)\tau^{-1}\mathbb E_a
       \langle\mathcal D_{\geq3},F_K\rangle_{\rm HS}\,dt\right|&\\
 \leq C\bigl(T^{2-3\alpha}+KT^{1-3\alpha}
                    +K^2T^{-3\alpha}\bigr)\|g_K\|_2
       &+C_JT^{-J}\|g_K\|_2.
 \end{aligned}
\end{equation}
The same coefficients paired with any fixed Schwartz test whose
Fourier support is compact and avoids zero tend to zero if
$\alpha>2/3$.
\end{lemma}

\begin{proof}
Set $R_2=\eta-2r$ and $R_3=\eta-2r-2r^2$, where
$\eta=e^{2r}-1$ and $r=h-u$. These coefficients have fixed compact
support, and
\[
 \|r\|_\infty\leq CT^{-\alpha},\qquad
 \|\nabla u\|_\infty\leq CT^{1-\alpha},\qquad
 |R_2|\leq Cr^2,\quad |R_3|\leq C|r|^3.
\]
Expand \eqref{eq:direct-kernel} and remove the exact linear row
\eqref{eq:exact-linear-numerator} and the quadratic terms of
\eqref{eq:quadratic-kernel-table}. The remainder is
\begin{equation}\label{eq:direct-higher-coefficients}
 \eta|\nabla u|^2-R_2\,ik\cdot\nabla u
                          +R_3\zeta_1\cdot\zeta_2,
\end{equation}
up to the quadratic cutoff errors already bounded. The coefficient
$L^2$ norms are $CT^{2-3\alpha}$, $CT^{1-3\alpha}$, and
$CT^{-3\alpha}$, with output factors $1$, $|k|$, and $|k|^2$
from the null-vector identities. The $|k|^2$ in
$\widehat{\Delta g_K}$ cancels the normalized chord weight
$|k|^{-2}$, while $c_{tT}$ is bounded on the annulus. Plancherel
and Cauchy--Schwarz give \eqref{eq:direct-higher-bound} for each
conductivity and their difference. For a fixed test away from zero,
the output factors are bounded and $T^{2-3\alpha}\to0$ if
$\alpha>2/3$.
\end{proof}

After division by $K^2\|g_K\|_2$, the physical errors are
\[
 K^{-2}T^{2-3\alpha}+K^{-1}T^{1-3\alpha}+T^{-3\alpha}.
\]
They are $O(K^{-3\alpha})$ for $\alpha>2/3$ and $T\geq10K$,
so are absorbed in $K^{-2\alpha}$. Together with the nonlinear-source
trace bound in Section~\ref{sec:shell} and the exact identity of
Section~\ref{sec:identity}, these estimates give the recurrence in
Section~\ref{sec:bootstrap}.

\section{Regularity gain and the conductivity identity}
\label{sec:bootstrap}

The positive linear term controls each dyadic piece of $g$; the quadratic
estimate then improves its regularity.  After finitely many steps, $g$
and $w$ have more than two total Sobolev derivatives, allowing passage
to a limiting equation and an energy test.

Throughout this section,
\[
 g=h_1-h_2,\qquad w=h_1+h_2,\qquad
 N=20T,\qquad \tau=tT,\quad 1\le t\le2.
\]
The real functions $g,w\in C_c^\alpha(\mathbb R^3)$ and the averaging
measures are as in Sections~\ref{sec:shell}--\ref{sec:residue}; the low
pass remains fixed during the $t$ average.  Constants depend on the
support, ellipticity, H\"older bounds and cutoffs.
Write $L=1+\log T$ and
\begin{equation}
 p=4\alpha-3,\qquad
 \alpha_* =\frac{37-2\sqrt{134}}{17}.
 \label{eq:bootstrap-parameters}
\end{equation}
\begin{proposition}[Regularity gain]\label{prop:regularity-gain}
Let $\Omega\subset\mathbb R^3$ be a bounded Lipschitz domain, and let
$\gamma_1,\gamma_2\in C^{0,\alpha}(\overline\Omega)$ be uniformly
positive real scalar conductivities, where $\alpha_*<\alpha<1$.
Suppose their full Dirichlet-to-Neumann maps agree. Take the common
exterior extensions of Lemma~\ref{lem:common-extension}, normalized
to equal one outside a compact subset of $B(0,1)$, and set
$h_j=\tfrac12\log\gamma_j$ and $g=h_1-h_2$. Then
$g\in H^{2-\alpha+\varepsilon}(\mathbb R^3)$ for some $\varepsilon>0$.
When $\alpha=9/10$, one application of the dyadic estimate gives
$g\in H^{5/4}(\mathbb R^3)$.
\end{proposition}

\subsection{From the averaged identity to a dyadic recurrence}

Let \(F_f=H^{\mathsf T}M_fH\), with \(\widehat f\) smooth and supported
in \(r_0\le |k|\le2K\), \(r_0>0\). For \(T\ge10K\) sufficiently large,
average Corollary~\ref{cor:tested-identities} in \(t\). Writing
\(\mathcal L^{\rm lin}+\mathcal L^{\rm quad}=\mathcal A_T-\mathcal D_{\ge3}\)
and applying Proposition~\ref{prop:retained-trace} gives
\begin{equation}\label{eq:tested-average}
\begin{aligned}
\left|\int\left(c_T(k)\widehat g(-k)-\frac{\overline I_T(k)}{|k|^2}\right)
                    \overline{\widehat f(-k)}\,dk\right|
&\le CL^C T^{-p}\sup_{a,t}\|F_f\|_{\rm op}
        +C_J T^{-J}r_0^{-1/2}\|f\|_2\\
&\quad+\left|\mathbb E\big[\tau^{-1}
          \langle\mathcal D_{\ge3},F_f\rangle_{\rm HS}\big]\right|.
\end{aligned}
\end{equation}
A dyadic test in this estimate improves the regularity of \(g\).
A fixed test then identifies its equation.

Let $K\ge1$ be dyadic, put $g_K=P_Kg$ and $X=\|g_K\|_2$, and suppose that
\begin{equation}
 \|P_Mg\|_2\le C_b M^{-b}\quad(M\ge1),
 \qquad \alpha\le b<2-\alpha.
 \label{eq:dyadic-hypothesis}
\end{equation}
Compact support and the H\"older difference estimate for the mean-zero
dyadic kernel give the seed $b=\alpha$ and
$\|P_Mw\|_2\lesssim M^{-\alpha}$.

Use \eqref{eq:tested-average} with \(f=\Delta g_K\). The test operator is \(F_K=H^{\mathsf T}M_{\Delta g_K}H\).  For $T\ge10K$,
Lemma~\ref{lem:linear-positive} gives the exact linear lower bound
$cK^2X^2$, without a cutoff error, and
\begin{equation}
 \|F_K\|_{\mathrm{op}}\lesssim K^{2-\alpha}.
 \label{eq:dyadic-test-norm}
\end{equation}
The normalized trace error in Proposition~\ref{prop:retained-trace}
therefore contributes at most
$CL^C K^{2-\alpha}T^{-p}$ to the scalar inequality.

Lemma~\ref{lem:quadratic-annulus} bounds the quadratic term by
$C_bA_{K,T,b}X$, where
\begin{equation}
 A_{K,T,b} = K^{2-2\alpha}+T^{2-\alpha-b}
       +K^{17/2-2\alpha}T^{-2}
       +K^{7/2}T^{-2\alpha}.
 \label{eq:quadratic-coefficient}
\end{equation}
These terms come respectively from the smooth low-input product,
intermediate caps, exceptional cone and high-input residue.
The cap sum uses $w$ in $L^\infty$ and $g$ in $L^2$;
$\sum_{16K\le M\lesssim T}M^{2-\alpha-b}\lesssim_b T^{2-\alpha-b}$
requires $b<2-\alpha$.
Lemma~\ref{lem:direct-higher} bounds the direct higher-order terms by
$CB_{K,T}X$, where
\begin{equation}
 B_{K,T}=T^{2-3\alpha}+KT^{1-3\alpha}+K^2T^{-3\alpha}.
 \label{eq:physical-coefficient}
\end{equation}
For the quadratic cutoff error, \eqref{eq:annular-cutoff-error} with
$f=\Delta g_K$ and $r_0=K/2$ gives
\[
 |\mathcal E_T(\Delta g_K)|
 \le C_JT^{-J}K^{3/2}X.
\]
Since $X\le\|g\|_2$ and $K\le T/10$, taking $J\ge R+3/2$ bounds
this and the rapid term of Lemma~\ref{lem:direct-higher} by $C_RK^{-R}$.
Thus
\begin{equation}
 cK^2X^2\le C_b(A_{K,T,b}+B_{K,T})X
        +CL^C K^{2-\alpha}T^{-p}+C_RK^{-R}.
 \label{eq:scalar-quadratic-inequality}
\end{equation}
Fix $R$ sufficiently large.  For $\alpha>2/3$ and $T\ge10K$,
\[
 K^{-2}B_{K,T}
 =T^{-3\alpha}+K^{-1}T^{1-3\alpha}
      +K^{-2}T^{2-3\alpha}
 \lesssim K^{-3\alpha}\lesssim K^{-2\alpha}.
\]
Divide \eqref{eq:scalar-quadratic-inequality} by $cK^2$ and use
$x^2\le ax+d\Rightarrow x\le a+\sqrt d$ for nonnegative $x,a,d$:
\begin{equation}
 \begin{split}
 \|P_Kg\|_2\lesssim_b{}&K^{-2\alpha}
   +K^{-2}T^{2-\alpha-b}
   +K^{13/2-2\alpha}T^{-2}
   +K^{3/2}T^{-2\alpha}\\
 &+L^C K^{-\alpha/2}T^{-p/2}+K^{-25}.
 \end{split}
 \label{eq:bootstrap-recurrence}
\end{equation}
Here $L^C$ still denotes a fixed logarithmic power; the constant may
grow as $b\uparrow2-\alpha$.

\subsection{The nine-tenths calculation}\label{subsec:nine-tenths}

At $\alpha=b=9/10$ we have $p=3/5$.  Set $T=K^3$ for all sufficiently
large $K$.  The decay exponents of the terms in
\eqref{eq:bootstrap-recurrence}, in their displayed order, are
\[
 \frac95,\qquad\frac75,\qquad\frac{13}{10},\qquad
 \frac{39}{10},\qquad\frac{27}{20},\qquad25.
\]
The logarithm occurs only in the fifth term and is absorbed by its
$1/20$ margin over $13/10$.  Hence
\begin{equation}
 \|P_Kg\|_2\lesssim K^{-13/10}.
 \label{eq:nine-tenths-dyadic}
\end{equation}
The bounded smaller bands are absorbed into the constant.  Dyadic
summation gives $g\in H^{5/4}$, since $5/4<13/10$; one use of the
recurrence has crossed $2-\alpha=11/10$.

\subsection{The full strict interval}

\begin{proof}[Proof of Proposition~\ref{prop:regularity-gain}]
Fix $\alpha_*<\alpha<1$.  Given $b$ as in
\eqref{eq:dyadic-hypothesis}, set
\[
 q=2-\alpha-b>0,\qquad
 \beta(b)=\frac{4-\alpha}{p+2q},\qquad T=10K^{\beta(b)}.
\]
Use this choice for $K\ge K_0$, absorbing bounded smaller bands into
the constant.  The intermediate and trace terms balance at exponent
\begin{equation}
 F(b)=2-\beta(b)q=\frac{\alpha+\beta(b)p}{2}.
 \label{eq:bootstrap-map}
\end{equation}
Writing $b=\alpha+x$, direct expansion gives
\begin{align}
 (p+2q)(F(b)-b)
 &=p(2-b)-(2b-\alpha)(2-\alpha-b)\notag\\
 &=2x^2-(1-\alpha)x-2\alpha^2+9\alpha-6.
 \label{eq:bootstrap-progress-polynomial}
\end{align}
For $0\le x\le2-2\alpha$ its minimum is attained at
$x=(1-\alpha)/4$ and equals
\begin{equation}
 m_\alpha=\frac{-17\alpha^2+74\alpha-49}{8}>0.
 \label{eq:bootstrap-minimum}
\end{equation}
The denominator satisfies $p\le p+2q=1-2x\le1$.
Thus $F(b)-b$ has a positive minimum on $[\alpha,2-\alpha]$.
Only this explicit function is extended to the endpoint; the
recurrence still requires $b<2-\alpha$.

Since $\beta\ge4-\alpha>1$, we have $T\ge10K$, and the other
decay exponents are bounded below by
\begin{equation}
 d_\alpha=
 \min\left\{2\alpha,\ \frac32,
              \ 2\alpha(4-\alpha)-\frac32,\ 25\right\}
 >2-\alpha.
 \label{eq:auxiliary-margin}
\end{equation}
These inequalities hold for $\alpha>4/5$, hence for $\alpha>\alpha_*$.
The cone exponent is bounded below by
$2(4-\alpha)-(13/2-2\alpha)=3/2$.

Choose $\eta>0$ with
\[
 8\eta<
 \min\left\{\min_{\alpha\le b\le2-\alpha}(F(b)-b),
                   d_\alpha-(2-\alpha)\right\}.
\]
The strict margins absorb logarithms.  While $b\le2-\alpha-\eta$,
\eqref{eq:bootstrap-recurrence} improves $b$ to $b+\eta/2$.
After finitely many steps, $b\in(2-\alpha-\eta,2-\alpha)$, and one
last application gives $2-\alpha+\eta$.  Only finitely many
exponents strictly below $2-\alpha$ are used, so their constants are
finite.  Dyadic summation with $\varepsilon=\eta/2$ gives
\begin{equation}
 g\in H^{2-\alpha+\varepsilon}(\mathbb R^3)
 \quad\text{for some }\varepsilon>0.
 \label{eq:improved-sobolev}
\end{equation}
At $\alpha=\alpha_*$, \eqref{eq:bootstrap-minimum} vanishes at an
interior exponent, so this argument makes no endpoint assertion.
\end{proof}

\subsection{The limiting distributional equation}

\begin{proposition}[Limiting conductivity equation]
\label{prop:limiting-equation}
Under the assumptions of Proposition~\ref{prop:regularity-gain},
$\Delta g+\nabla w\cdot\nabla g=0$ in distributions on $\mathbb R^3$.
The product is the Sobolev duality product defined in
\eqref{eq:sobolev-product-definition}.
\end{proposition}

\begin{proof}
Choose a Schwartz function $\psi$ whose Fourier transform has compact
support away from zero. Apply \eqref{eq:tested-average} with
\(f=-\Delta\psi\). The corresponding test operator \(H^{\mathsf T}M_fH\)
has norm bounded independently of \(T\).  The trace and direct physical errors vanish
since $p>0$ and $2-3\alpha<0$.  The quadratic cutoff error vanishes
with a constant depending on the fixed frequency gap of $\psi$.

Dyadic summation of $\|P_Mw\|_2\lesssim M^{-\alpha}$ gives
$w\in H^{\alpha-\delta}$ for every $0<\delta<\alpha$.
Choose $0<\delta<\min\{\alpha,\varepsilon\}$ and set
\[
 s=2-\alpha+\varepsilon,\qquad r=\alpha-\delta;
 \qquad s+r>2.
\]
For $|k|\le R$, comparability of shifted Sobolev weights and
Cauchy--Schwarz give
\begin{equation}
 \begin{split}
 &\int_{\mathbb R^3}|\xi|\,|\xi+k|
          |\widehat g(\xi)|\,|\widehat w(-k-\xi)|\,d\xi\\
 &\hspace{18mm}\le C_R\|g\|_{H^s}\|w\|_{H^r}.
 \end{split}
 \label{eq:residue-dominating-convolution}
\end{equation}
Indeed the remaining multiplier after inserting the weights
$\langle\xi\rangle^s\langle\xi+k\rangle^r$ is bounded because
$s+r>2$.  By \eqref{eq:Q-properties},
\[
 |Q_{tT}(k,\xi)|\le2|\xi|\,|\xi+k|,
 \qquad Q_{tT}(k,\xi)\longrightarrow(\xi+k)\cdot\xi
\]
for each fixed $k\ne0$, $t\in[1,2]$ and almost every $\xi$.
The chord factor is bounded and tends uniformly to one on compact
output frequencies.  Dominated convergence first in $(t,\xi)$ and
then in $k$, using \eqref{eq:residue-dominating-convolution}, yields
the identity for these tests:
\begin{equation}
 \Delta g+\nabla w\cdot\nabla g=0.
 \label{eq:limiting-conductivity-equation}
\end{equation}
To define the product and remove the frequency restriction, choose
\begin{equation}
 1-\alpha<\sigma<\min\{\alpha,1-\alpha+\varepsilon\}.
 \label{eq:energy-sigma}
\end{equation}
This interval is nonempty since $\alpha>1/2$.
Taking also $\delta<\alpha+\sigma-1$ gives
$\nabla w\in H^{-\sigma}$ and $\nabla g\in H^\sigma$.
For smooth compactly supported $\varphi$, define
\begin{equation}
 \langle\nabla w\cdot\nabla g,\varphi\rangle
   =\sum_{j=1}^3
        \langle\partial_jw,\varphi\partial_jg\rangle_
                     {H^{-\sigma},H^\sigma}.
 \label{eq:sobolev-product-definition}
\end{equation}
Smooth Fourier truncations converge in these Sobolev spaces, and a
fixed Schwartz function multiplies $H^\sigma$ boundedly.
Their ordinary product formula and
\eqref{eq:residue-dominating-convolution} therefore identify this
product with the limiting convolution for every compact Fourier
test support, including at zero.
The convolution is locally bounded, as is $\widehat{\Delta g}$
because $g$ is compactly supported and integrable.  Their sum vanishes
off $k=0$; a locally bounded function supported at one point is zero.
Thus \eqref{eq:limiting-conductivity-equation} holds globally.
\end{proof}

\subsection{Proof of Theorem~\ref{thm:inverse}: the energy argument}

\begin{proof}
For $\alpha_*<\alpha<1$, apply Propositions~\ref{prop:regularity-gain}
and~\ref{prop:limiting-equation}.  Choose $\sigma$ as in
\eqref{eq:energy-sigma} and $\sigma<\alpha'<\alpha$.
Set $w_m=P_{\le m}w$ and $\varphi_m=e^{w_m}g$.
Each $\varphi_m\in H^1\cap C_c^\alpha$, with uniformly bounded
$C^\alpha$ norm since low passes are bounded on $C^\alpha$.
The fractional difference norm gives
\begin{equation}
 \|fu\|_{H^\sigma}\le C_{\sigma,\alpha'}
        \|f\|_{C^{\alpha'}}\|u\|_{H^\sigma}.
 \label{eq:holder-sobolev-multiplier}
\end{equation}
The term involving differences of $f$ is bounded by
$[f]_{C^{\alpha'}}^2\|u\|_2^2
\int_0^1\rho^{2(\alpha'-\sigma)-1}\,d\rho$;
the other terms follow from $\|f\|_\infty$.

Mollification approximates $\varphi_m$ by smooth compactly supported
tests in both $H^1$ and $C^{\alpha'}$.  The two sides of
\eqref{eq:limiting-conductivity-equation} converge respectively by
$g\in H^1$ and \eqref{eq:holder-sobolev-multiplier}.
Testing with $\varphi_m$ and applying the chain rule to smooth $w_m$
therefore gives
\begin{equation}
 \int e^{w_m}|\nabla g|^2
   =\langle\nabla(w-w_m),e^{w_m}g\nabla g\rangle.
 \label{eq:energy-cancellation}
\end{equation}
The second factor is uniformly bounded in $H^\sigma$; the first
converges to zero in $H^{-\sigma}$ since $w\in H^{1-\sigma}$.
As $w_m\to w$ uniformly, dominated convergence gives
\[
 \int e^w|\nabla g|^2=0.
\]
Positivity and compact support imply $g=0$, so the conductivities agree.
The Lipschitz case follows by inclusion in an admissible sub-Lipschitz
H\"older class.
\end{proof}

\section{Boundary measurements}\label{sec:boundary}
Unique continuation has two consequences for boundary measurements:
agreement in a collar allows data on separate patches to determine the
full map, while pointwise order allows one power reading to distinguish
conductivities without a collar assumption.

\subsection*{Voltages and currents on different patches}

Let \(\Omega=B(0,1)\subset\R^3\), fix \(0<\rho<1\), and let
\(A_\rho=\{x:\rho<|x|<1\}\). For nonempty relatively open
\(\Gamma_D,\Gamma_N\subset\partial\Omega\), equality of patch measurements means
\begin{equation}\label{eq:patch}
 \langle(\Lambda_{\gamma_1}-\Lambda_{\gamma_2})f,g\rangle=0
 \quad\bigl(f\in C_c^\infty(\Gamma_D),\ 
            g\in C_c^\infty(\Gamma_N)\bigr).
\end{equation}
The test functions are extended by zero, and the patches may be disjoint.
The smooth scalar corollary in a recent OpenAI
preprint~\cite[Corollary~1.3]{OpenAISmooth} treats an arbitrary common input
and observation patch without a collar assumption. Here the common collar
allows rough coefficients and disjoint patches.
For smooth metrics and a single patch, Daudé, Enciso, Helffer,
Kamran and Nicoleau proved propagation of boundary data along a common
collar~\cite[Theorem 1.1]{DEHKN}. We use their argument with a weak conormal
derivative and Theorem~\ref{thm:ucp}.

\begin{proposition}\label{prop:collar}
Let \(\gamma_1,\gamma_2\in L^\infty(\Omega)\) be real scalar conductivities
with \(0<c\le\gamma_j\le C<\infty\) almost everywhere.
Suppose \(\gamma_1=\gamma_2=a\) almost everywhere in \(A_\rho\), where
\(a\in C^{0,1/2}(\overline{A_\rho})\).
Then \eqref{eq:patch} is equivalent to
\(\Lambda_{\gamma_1}=\Lambda_{\gamma_2}\) on the entire boundary.
\end{proposition}

\begin{proof}
Put \(D=\Lambda_{\gamma_1}-\Lambda_{\gamma_2}\). Fix
\(f\in H^{1/2}(\partial\Omega)\) with \(Df=0\) on a nonempty open
patch \(G\). We show that \(Df=0\) globally.
The difference \(w=u_{\gamma_1}^f-u_{\gamma_2}^f\) has zero boundary
trace and satisfies \(\divg(a\nabla w)=0\) in the collar.
Choose a small ball \(U\) centered on \(G\), with
\(U\cap\partial\Omega\subset G\) and \(U\cap\Omega\subset A_\rho\).
The zero extension of \(w\) belongs to \(H^1(U)\). Radial reflection
extends \(a\) to a positive \(C^{0,1/2}\) coefficient on a smaller
\(U\). For \(\phi\in C_c^\infty(U)\),
\[
 \int_U a_{\rm ext}\nabla w_{\rm ext}\cdot\nabla\phi
 =\int_{U\cap\Omega}a\nabla w\cdot\nabla\phi
 =\langle Df,\phi|_{\partial\Omega}\rangle=0 .
\]
Since the extension vanishes on the exterior part of \(U\), weak unique
continuation gives \(w=0\) in \(U\), then throughout the connected collar.
Multiplying any \(H^1\) lift by a smooth cutoff equal to one near the
boundary gives a lift supported in the collar. Testing with these lifts
gives \(Df=0\).

Apply this implication with \(G=\Gamma_N\) to obtain \(Df=0\) for
every \(f\in C_c^\infty(\Gamma_D)\). Symmetry then gives \(Dh=0\)
on \(\Gamma_D\) for every \(h\in H^{1/2}(\partial\Omega)\); a second
application gives \(Dh=0\) globally. The converse is restriction.
\end{proof}

\begin{corollary}\label{cor:arbitrary}
In the ball, suppose \(\gamma_1,\gamma_2\in C^{0,\alpha}(\overline\Omega)\)
are real and uniformly elliptic, with
\((37-2\sqrt{134})/17<\alpha\le1\), and coincide in \(A_\rho\).
Then \eqref{eq:patch} holds if and only if
\(\gamma_1=\gamma_2\) in \(\Omega\), even when their difference changes sign.
\end{corollary}
\begin{proof}
The common collar coefficient is \(C^{0,1/2}\). Apply
Proposition~\ref{prop:collar} and Theorem~\ref{thm:inverse}.
\end{proof}

The common collar values need not be known. Ammari and Uhlmann proved
same-patch recovery of a Schr\"odinger potential known near the
boundary~\cite{AU}. For \(W^{2,\infty}\) conductivities known near the
boundary, Alessandrini and Kim quantify the passage from local to global
data~\cite[Theorem~3.1]{AK}.

\subsection*{A single power measurement for ordered conductivities}

For one voltage \(f\), the measured power is \(P_\gamma(f)=
\langle\Lambda_\gamma f,f\rangle\). For ordered conductivities, this scalar
distinguishes a contrast of positive measure, even with empty interior:
the solution for the smoother coefficient has nonzero gradient almost
everywhere.

\begin{lemma}\label{lem:crit}
Let \(\Omega\subset\R^n\), \(n\ge2\), be connected, and let the real scalar
coefficient \(\gamma\) be locally uniformly elliptic: on every
\(K\Subset\Omega\), \(0<c_K\le\gamma\le C_K<\infty\) almost everywhere.
Suppose \(\divg(\gamma\nabla\cdot)\) has strong unique continuation.
If \(u\in H^1_{\rm loc}(\Omega)\) is a nonconstant real weak solution,
its critical set \(\{x:\nabla u(x)=0\}\) has measure zero.
\end{lemma}

\begin{proof}
If the critical set \(E\) had positive measure, take a density point \(x\)
of \(E\) which is also a Lebesgue point of \(u\). Write
\(F(r)=\int_{B_r(x)}|\nabla u|^2\) and
\(\theta(r)=|B_r(x)\setminus E|/|B_r(x)|\). On interior balls,
Caccioppoli's inequality, normalized Sobolev--Poincaré with
\(q=2n/(n+2)\) for \(n>2\) and \(q=4/3\) for \(n=2\), and Hölder's
inequality on \(B_{2r}(x)\setminus E\) give
\[
 \begin{aligned}
 F(r)&\le C r^{-2}\|u-u_{B_{2r}}\|_{L^2(B_{2r})}^2\\
     &\le C |B_{2r}|\left(\frac{1}{|B_{2r}|}
                    \int_{B_{2r}}|\nabla u|^q\right)^{2/q}
      \le C\,\theta(2r)^{2/q-1} F(2r).
 \end{aligned}
\]
Here \(u_{B_s}\) is the mean on \(B_s(x)\), and \(2/q-1\) equals
\(2/n>0\) for \(n>2\) and \(1/2\) for \(n=2\).
Since \(\theta(r)\to0\), for every \(m>0\) the factor multiplying \(F(2r)\) is at most
\(2^{-m}\) for all sufficiently small \(r\). Dyadic iteration thus
gives \(F(r)=O_m(r^m)\). Poincaré's inequality now gives
\(|B_r|^{-1}\int_{B_r}|u-u_{B_r}|^2\le C r^{2-n}F(r)\).
In particular \(|u_{B_r}-u_{B_{r/2}}|=O_m(r^{(m+2-n)/2})\);
summing down the dyadic balls for \(m>n-2\) gives the same bound for
\(|u_{B_r}-u(x)|\). Hence \(u-u(x)\) vanishes to infinite order
in \(L^2\) at \(x\). Strong unique continuation forces \(u\) to be constant.
\end{proof}

\begin{corollary}\label{cor:power}
Let \(\Omega\subset\R^n\), \(n\ge2\), be a bounded connected Lipschitz domain.
Fix any nonconstant real \(f\in H^{1/2}(\partial\Omega)\).
Suppose \(\gamma\in L^\infty(\Omega)\cap C^{0,1/2}_{\rm loc}(\Omega)\) and
\(\kappa\in L^\infty(\Omega)\) are real and uniformly elliptic. If
\(\kappa\ge\gamma\) almost everywhere and they differ on a set of positive
measure, then \(P_\kappa(f)>P_\gamma(f)\).
If \(\kappa\le\gamma\) and they differ on a set of positive measure,
the inequality reverses. Consequently, for comparable \(\kappa\) and
\(\gamma\), \(P_\kappa(f)=P_\gamma(f)\) if and only if
\(\kappa=\gamma\) almost everywhere.
\end{corollary}

\begin{proof}
Write \(u=u_\gamma^f\). The variational comparison gives
\[
 \int_\Omega \frac{\gamma}{\kappa}(\kappa-\gamma)|\nabla u|^2
 \ \le\ P_\kappa(f)-P_\gamma(f)\
 \le\int_\Omega(\kappa-\gamma)|\nabla u|^2 .
\]
Indeed, with \(z=u_\kappa^f-u\), the power difference equals the
right-hand integral minus \(\int_\Omega\kappa|\nabla z|^2\). Testing the
equation for \(z\) against \(z\) and applying Cauchy--Schwarz bounds the
subtracted term by
\(\int_\Omega (\kappa-\gamma)^2|\nabla u|^2/\kappa\).
The trace makes \(u\) nonconstant. Theorem~\ref{thm:ucp} and
Lemma~\ref{lem:crit} give \(|\nabla u|>0\) almost everywhere.
Use the lower bound for \(\kappa\ge\gamma\) and the upper bound for
\(\kappa\le\gamma\).
\end{proof}

In the ball, choose a nonconstant smooth \(f\) supported in any prescribed
open patch. Its power uses current only on that patch, with no collar
assumption. For disjoint voltage and observation patches, a common collar
as in Proposition~\ref{prop:collar} allows comparison using one voltage:
equality of its current distribution on the observation patch implies
\(Df=0\), hence equality of the powers. This observation requires a
current distribution, not one scalar reading. The conclusion distinguishes
comparable pairs; two coefficients above the same reference may be
incomparable.

Single-measurement bounds for inclusions~\cite{ARS,BFV} and monotonicity
arguments using critical sets~\cite[Lemma 2.2 and §1]{GKS} are established.
Here scalar half-Hölder continuation supplies the critical-set conclusion
for every prescribed nonconstant voltage. Huang and Jiang give quantitative
critical-set estimates for Hölder coefficients under an additional doubling
hypothesis~\cite[Theorem 1.10]{HJ}.

\section{Concluding remarks}\label{sec:ending}
Does the full Dirichlet-to-Neumann map determine every scalar
\(C^{0,\alpha}\) conductivity in three dimensions for \(\alpha>1/2\)?
The rough correction in \eqref{eq:deterministic-blocks} is already small
in this range. The cubic error decays for \(\alpha>2/3\) and the trace
error \(T^{3-4\alpha}\) for \(\alpha>3/4\). The stronger restriction
\(\alpha>\alpha_*\) enters when \eqref{eq:bootstrap-progress-polynomial}
must give a strict gain at every intermediate regularity. The measurable
counterexample~\cite{OpenAI} leaves open whether nonuniqueness is
possible at any positive Hölder exponent.

Does strong unique continuation for the scalar equation persist below
\(1/2\) in dimensions \(n\ge3\)? On a fixed annulus, the error from
mollification in Section~\ref{sec:ucp} carries a factor
\(\tau^{1/2-\alpha}\) relative to the term that absorbs it. Shrinking
the ball suffices at \(\alpha=1/2\). Below that exponent the factor
grows with the Carleman parameter.

\appendix
\section{Measurability of the spectral constraints}\label{app:measurability}
\begin{proof}[Proof of Lemma~\ref{lem:measurable-constraints}]
Partition $S^2$ into Borel subsets of finitely many patches with continuous
orthonormal frames $(e_1(a),e_2(a))$ for $a^\perp$. Writing
$b=\cos\theta\,e_1(a)+\sin\theta\,e_2(a)$ identifies the incident spaces
with $\mathcal H=L^2(S^1)$. Use rational complex spans of Fourier modes
and Hermite functions as countable dense test sets in $\mathcal H$ and
$\mathcal V=L^2(\mathbb R^3)$. Strong measurability below concerns the image
of each fixed vector.

To handle the singular multiplier, replace $A$ by
\[
 A_m=\mathbf1_{\{|\xi|\leq m,\ |d_{a,\tau}(\xi)|\geq m^{-1}\}}(D)
             |d_{a,\tau}(D)|^{-1/2}.
\]
Their symbols are jointly measurable and bounded, so their images are
measurable in Fourier space. For Schwartz $v$, local integrability of
$|d|^{-1}$ at the circle and decay at infinity give $A_mv\to Av$ in $H^1$
for each parameter. The localized estimates \eqref{eq:localized-A} hold
uniformly in $m$: the convolution proof of \eqref{eq:shell-local} uses
majorants unchanged by this restriction. Density extends convergence to
$H^1_{\mathrm{loc}}$ for every $v\in\mathcal V$.

The shell indicators and incident integral are also measurable. Insert
$A_mP_s$ and $H$ into \eqref{eq:weak-Phi}--\eqref{eq:source-operators}.
The bounded compact coefficients and Cauchy--Schwarz make their integrals
measurable. Local $H^1$ convergence gives measurable matrix coefficients
for $K_{j,\pm},S_{j,\pm},B_j$ on the dense sets, and boundedness extends
this to all vectors. Separability and Pettis' theorem give strong
measurability, including for adjoints by interchanging matrix entries.
For fixed $T$ the localized estimates bound these operator norms uniformly
in $(a,t)$; products of the fields are measurable by simple-vector
approximation.

Let $f_m$ equal one on $[-1/5,1/5]$, decrease linearly to zero at
$|x|=1/5+1/m$, and vanish beyond. Polynomial approximation on a common
spectral interval makes $f_m(B_j)$ strongly measurable. Bounded spectral
convergence gives $f_m(B_j)\to Q_j$ strongly, including cutoff endpoint
eigenvalues. Thus $K'_{j,\pm}$ is measurable, and the norm-convergent series
\[
 (T'_{j,\pm})^{-1}
     =\sum_{n=0}^\infty(-R_\pm K'_{j,\pm})^nR_\pm
\]
gives measurability of the inverse and its adjoint.

For either constraint $F$ in \eqref{eq:incident-constraints}, $F,F^*$
are consequently measurable. Continuous functional calculus makes
$(I+nF^*F)^{-1}$ measurable, and its strong limit
\[
 \Pi=\operatorname*{s-lim}_{n\to\infty}(I+nF^*F)^{-1}
\]
is the kernel projection. Operator norms are countable dense-set suprema;
squared Hilbert--Schmidt norms are basis sums; discarded ranks are
$\operatorname{rank}(I-\Pi)=\sum_k\|(I-\Pi)e_k\|^2$.
Trace norms are suprema of finite matrix sections' trace norms.
Thus every averaged quantity is measurable.
\end{proof}

\section*{AI statement}
AI models assisted with the development and writing of this work.
Gemini 4 Neon assisted with the proofs and exposition, and GPT-6 Astra and
Claude Fable 5.2 assisted with mathematical review.
The author takes full responsibility for all mathematical results and the contents of this manuscript.

\end{document}